\documentclass[11pt, reqno]{amsart}

\usepackage[T1]{fontenc}
\usepackage{amsmath,amssymb,mathrsfs}
\usepackage{microtype}
\usepackage[hidelinks]{hyperref}
\allowdisplaybreaks 
\usepackage{mathtools}
\usepackage{indentfirst}
\usepackage{cite}
\usepackage{latexsym}
\usepackage[dvips]{epsfig}
\usepackage{color}
\date{}

\numberwithin{equation}{section}

\newcommand{\R}{\mathbb{R}}
\newcommand{\Sph}{\mathbb{S}}

\newcommand{\Div}{\operatorname{div}}

\newcommand{\osc}{\operatorname{osc}}
\newcommand{\N}[2]{\lVert #1\rVert_{#2}}
\newcommand{\dt}{\,\mathrm{d}t}
\newcommand{\dx}{\,\mathrm{d}x}
\newcommand{\dd}{\,\mathrm d}
\newcommand{\wt}{\bar x}
\newcommand{\e}{\mathrm e}

\usepackage{graphics}
\usepackage{epsfig}
\theoremstyle{plain}
\newtheorem{theorem}{Theorem}[section]
\newtheorem{lemma}[theorem]{Lemma}
\newtheorem{proposition}[theorem]{Proposition}
\theoremstyle{definition}

\theoremstyle{remark}
\newtheorem{remark}{Remark}[section]
\allowdisplaybreaks[1]
\title[Two-dimensional compressible nematic liquid crystal flows]
{Global strong solutions to two-dimensional compressible nematic liquid crystal flows with large data and vacuum}
\author{Yu~Mei}
\address[Yu Mei]{School of Mathematics and Statistics,  Northwestern Polytechnical University,  Xi'an 710129,  China}
\email{\href{mailto:yu.mei@nwpu.edu.cn}{yu.mei@nwpu.edu.cn}}

\author{Sen Yang}
\address[Sen Yang]{School of Mathematics and Statistics,  Northwestern Polytechnical University,  Xi'an 710129,  China}
\email{\href{mailto:senyang@mail.nwpu.edu.cn}{senyang@mail.nwpu.edu.cn}}


\begin{document}
	\begin{abstract}
		We study the Cauchy problem for the two-dimensional
		Va\u{\i}gant--Kazhikhov model of compressible nematic liquid crystal
		flows with constant shear viscosity $\mu>0$ and bulk viscosity
		$\lambda(\rho)=\rho^\beta$. For every $\beta>1$, we
		establish global existence and uniqueness of strong solutions with arbitrarily large initial data and vacuum provided the initial director  $d_0$ satisfies that
		$d_0\cdot e\ge-\varepsilon_*$ for some fixed $e\in\Sph^2$.  This work improves the results requiring hemisphere conditions of $d_0$, and achieve the range $\beta>1$ without any radially symmetric or smallness assumptions. 
	\end{abstract}
	\maketitle
	\section{Introduction and main result}\label{sec:intro}
	
	Nematic liquid crystals can flow while retaining a preferred direction
	of molecular alignment, which is described by a unit vector field $d\in\mathbb{S}^2$. Spatial variations of this director $d$
	cost elastic energy and exert a stress on the fluid. Conversely, the
	fluid transports the director.   The elastic energy goes back to Oseen
	\cite{Oseen} and Frank \cite{Frank}, and the balance laws and constitutive
	equations of nematic hydrodynamics were developed by Ericksen
	\cite{ericksen1961, ericksen1962} and Leslie \cite{leslie1968}. Lin and Liu \cite{Lin1989, lin1995} retained this interaction in a simplified
	model for incompressible nematic liquid crystals by adopting the
	one-constant approximation of the Oseen--Frank energy. For a survey
	of the mathematical theory, we refer to Lin and Wang
	\cite{LinReview}.
	
	In this paper, we consider the simplified Ericksen--Leslie
	system for a compressible isentropic flow in $\R^2$, which reads
	\begin{equation}\label{system}
		\left\{\begin{aligned}
			&\rho_t+\Div(\rho u)=0,\\
			&(\rho u)_t+\Div(\rho u\otimes u)+\nabla P
			=\mu\Delta u+\nabla((\mu+\lambda)\Div u)-\Div S,\\
			&d_t+u\cdot\nabla d=\Delta d+|\nabla d|^2 d,\qquad |d|=1 .
		\end{aligned}\right.
	\end{equation}
	Here $\rho=\rho(x,t)\ge0$, $u=(u_1,u_2)(x,t)\in\R^2$ and
	$d=(d_1,d_2,d_3)(x,t)\in\Sph^2$ denote the density, the velocity
	and the director, respectively, for $x\in\R^2$ and $t>0$.
	We take the pressure $P$ to be
	\begin{equation}\label{gamma-law}
		P(\rho)=\rho^\gamma,\qquad\gamma>1
	\end{equation}
	and the shear viscosity $\mu$ and the
	bulk viscosity $\lambda$ to be
	\begin{equation}\label{laws}
		 \mu=\text{const.}>0,\qquad\lambda(\rho)=\rho^\beta,\quad \beta>1 .
	\end{equation}
	The Ericksen stress $S$ is defined by 
\begin{equation}\label{definition-S}
		S=(\nabla d)^{\mathsf T}(\nabla d)-\frac12|\nabla d|^2 I_2,
\end{equation}
	where $\nabla d$ is a $3\times 2$ matrix with columns $\partial_id$, for $i=1,2$.

	System \eqref{system} couples the compressible Navier--Stokes
	equations with the transported heat flow of harmonic maps into
	$\Sph^2$. This coupling creates difficulties that are substantially more delicate than those appearing in either subsystem separately. For example, the Ericksen stress $S$, in the momentum equation of \eqref{system}, is quadratic of $\nabla d$ and supercritical. Moreover, the transport of director leads to the lack of monotonic type inequalities for the classical harmonic-map heat flow so that concentration of the director gradient may appear. Consequently, the estimate of space-time $L^4$ bound on $\nabla d$, not only the upper bound of density, is the key issue to obtain global strong solutions of \eqref{system}-\eqref{laws}.  The first issue about the upper bound of density already arises in the subsystem compressible isentropic Navier--Stokes equations. For the viscosity laws in \eqref{laws}, Va\u{\i}gant and Kazhikhov \cite{VK}
	proved global existence for large periodic data
	with strictly positive density when $\beta>3$. Huang and Li
	\cite{HLperiodic,HLplane} investigated the periodic and Cauchy
	problems with vacuum for
	$\beta>4/3$. Huang-Su-Yan-Yu \label{HuangSu2024} extended the range of $\beta$ to $\beta>1$ for
	radial flows in a disk. More recently, Fan-Jiang-Li-L\"u \cite{FJLL} considered a class of bulk viscosities
	including all powers $\rho^\beta$ with $\beta>1$. The linear law
	$\lambda(\rho)=\rho$ was studied by Li-Liang-Ye \cite{LLY}
	in the whole plane and by Fan-Huang-Lei \cite{FHL} on the
	torus. The issue about the space-time $L^4$ bound of $\nabla d$ has the following obstruction. The basic energy-dissipation law
	only controls the space-time $L^2$ bound of tensor field $\tau(d):=\Delta d+|\nabla d|^2d$. Since $|d|=1$, we have $$\|\Delta d\|_2^2=\|\tau(d)\|_2^2+\|\nabla d\|_4^4.$$ For two-dimensional flows, the interpolation inequality $\|\nabla d\|_4^4\leq C\|\nabla d\|_2^2\|\Delta d\|_2^2$ allows us to absorb the last term when the Dirichlet energy is small. For finite Dirichlet energy maps, the dissipation alone cannot
	control $\|\nabla d\|_4^4$. For example, inverse stereographic projection is a nonconstant harmonic map from $\mathbb{R}^2$
	into $\mathbb{S}^2$ with finite Dirichlet energy and  $\Delta d+|\nabla d|^2d=0$.
	
	Lei-Li-Zhang \cite{LLZ} recovered coercivity
	$$\|\Delta d\|_2^2+\|\nabla d\|_4^4\leq C(\delta,\|\nabla d\|_2)\|\tau(d)\|_2^2$$
	 under a geometric angle condition $d_3>\delta>0$ for some $e\in \mathbb{S}^2$. Moreover, if $d_{0,3}>\delta>0,$ the maximum principle keeps $d_{3}(t)>\delta>0$. With this rigidity theorem, they proved global regularity for the two-dimensional incompressible flow and the harmonic map heat flow. Jiang, Jiang and Wang \cite{jiangFjiangS2014} use this geometric angel condition of $\mathbb{S}^1$-valued directors, that is $d_{0,2}>\delta>0$, for the two-dimensional compressible flow with constant viscosities, and obtained global weak solutions with large energy for Cauchy problem. However, for the global weak solutions of initial boundary value problems in \cite{jiangFjiangS2014}, they still require smallness assumption of basic energy.
	
	 For three dimensional compressible flow in bounded domains, Jiang-Jiang-Wang \cite{jiangFjiangS2013} proved global weak solutions allowing large energy but for $|d_0|\leq 1$, and $d_{0,3}$ being close to $1$. This global weak solutions result was improved by Lin-Lai-Wang \cite{LinJLaiB2015} under the hemisphere condition $d_0(x)\in\mathbb S^2_+$. The role of hemisphere condition is to ensure compactness theorem of Ginzburg-Landau approximations, which was firstly established by Lin-Wang \cite{LW} for the three-dimensional incompressible flow. Precisely, at a fixed time, the compactness theorem in \cite{LW} allows the weaker bound $d_{03}\geq -1+\kappa$ with $0<\kappa\leq 2$, provided $|d_\varepsilon|\leq 1$ and the energies and $L^2$ norms of the approximate
	 tension fields $\tau_\varepsilon:=\Delta d_\varepsilon+\frac{1}{\varepsilon^2}(1-|d_\varepsilon|^2)d_\varepsilon$ are uniformly bounded. A nonconstant harmonic sphere would cover all of $\mathbb{S}^2$, so
	 this bound rules out such a sphere in the blow-up analysis. The resulting strong convergence of $\nabla d_\varepsilon$ in $L^2$ permits passage to the limit in the Ericksen stress. In dimension two, Du, Huang
	 and Wang \cite{DHW} passed to the limit in the incompressible flow without a hemisphere condition by exploiting compensated compactness of the stress itself. We can also refer to \cite{Hu_2013,gaotao2016,shibata2015} for global strong solutions with initial data being close to the equilibrium state $(1,  0,  \bar{d})$ with a constant vector $\bar{d} \in \mathbb{S}^2$, and \cite{LiJXuZ2018, WangT2016, LiuYZhongX2021,SunYZhongX2023} for global strong solutions with initial data  having small energy and allowing vacuum. 
	
	For two-dimensional compressible flows with viscosities in \eqref{laws} and $\mathbb{S}^1$-valued director, Zhong and Zhou \cite{ZZ} proved the global strong solutions to the Cauchy problem with large data and vacuum for
	$\beta > \frac{4}{3}$ under the geometric angle condition $d_{0,2}\geq \delta>0$.  They obtained in \cite{Zhongxin2026} a corresponding result for the initial boundary value problem but required a stronger angel condition $d_{0,2}\geq\delta_\Omega>0$ for some $\delta_\Omega$ depending on $\Omega$. Very recently, Lei and Wang \cite{LW, LWbounded}
	removed the geometric angle condition in the $\mathbb{S}^1$ directors case, and obtained the global strong solution for $\beta>\frac{4}{3}$. Indeed, for $d\in\mathbb{S}^1$, by writing $d=(\cos\vartheta,\sin\vartheta)$, the director
	equation reduces to the scalar equation
	\[
	\vartheta_t+u\cdot\nabla\vartheta=\Delta\vartheta,
	\qquad |\Delta d+|\nabla d|^2d|=|\Delta\vartheta|.
	\]
	For $\Sph^2$-valued
	directors, the authors proved, in \cite{MY}, global well-posedness  of strong solutions for radially symmetric flows in a disk with  for every $\beta>1$,
	without any restriction on the image of $d_0$. The two settings share a simple geometric property. It is worth observing that $\partial_1 d$ and $\partial_2 d$ are linearly dependent in both cases. For $\mathbb{S}^1$-valued directors, both spatial derivatives lie in the tangent
	line to $\mathbb{S}^1$ at $d$. While, for a radial director, $d_i=\frac{x_i}{|x|}d_r$ for $x\neq 0$. For a general map from $\R^2$ into $\Sph^2$,
	the two derivatives of $d$ may span the tangent plane. In particular, inverse stereographic projection gives a nonconstant map of finite
	Dirichlet energy for which $\tau(d)$ vanishes identically. Thus the
	dissipation of the director energy alone cannot control $\|\nabla d\|_4$. 
	
	It is an interesting question that whether the bounds of $\|\nabla d\|_4$ can be controlled for non-radial directors whose initial image extends beyond a hemisphere. Even though the compactness theorem in \cite{LW} holds for approximations of harmonic maps whenever $d_{03}\geq -1+\kappa$ with $0<\kappa\leq2$. This condition can not be propagated for the evolving directors. To see the difficulty, let us define the height function $h=d\cdot e$. It satisfies
	\[
	(\partial_t+u\cdot\nabla-\Delta)h=|\nabla d|^2h.
	\]
	If $h$ is initially non-negative, it remains so by the maximum principle. A negative constant, however small in absolute value,
	is in general no longer a sub-solution of this equation.
	
	In this paper, we establish global well-posedness of strong solutions to the Cauchy problem \eqref{system}-\eqref{laws} without radial symmetry for every $\beta>1$ under a condition which allows $d_0(\R^2)$ to fill a spherical cap of angular radius greater than $\frac{\pi}{2}$. The permissible excess depends on the initial energy and the shear viscosity.
	
	More precisely, we supplement \eqref{system} with the initial
	condition
	\begin{equation}\label{initial}
		(\rho,\rho u,d)|_{t=0}=(\rho_0,\rho_0u_0,d_0),\qquad x\in\R^2,
	\end{equation}
	and the far-field condition
	\begin{equation}\label{far}
		(\rho,\rho u,d)(x,t)\longrightarrow (0,0,d_\infty)
		\quad\text{as } |x|\to\infty,\qquad t>0 ,
	\end{equation}
	where $d_\infty\in\Sph^2$ is a constant vector.
	
	Before stating the main results, we explain the notations and conventions used throughout this paper. 
	We denote
	\[
	\begin{aligned}
		\int f\,dx &= \int_{\mathbb R^2} f\,dx,\\
		D_tf &= \dot f = f_t+u\cdot\nabla f.
	\end{aligned}
	\]
	For $1\le p\le\infty$, we also denote the standard Lebesgue and Sobolev spaces as follows:
	\[
	L^r=L^r(\mathbb R^2),\qquad W^{s,r}=W^{s,r}(\mathbb R^2),\qquad H^s=W^{s,2}.
	\]
	where $\|\cdot\|_p$ denotes the $L^p$ norm. For $T>0$, we denote
	$L^p(0,T;Y)$ and $C([0,T];Y)$ by $L^p_tY$ and $C_tY$,
	respectively. We set
	$s_-=\max\{-s,0\}$.
	
	Our main result is stated as follows.
	
	\begin{theorem}\label{thm:main}
		Assume that $\gamma>1,\beta>1$ as in \eqref{gamma-law} and \eqref{laws} and that the initial data $(\rho_0, u_0, d_0)$ satisfy that, for $q>2$, $1<a<2$, $\rho_0\geq 0$, $|d_0|=1$, and 
		\begin{equation}\label{data}
			\wt^a\rho_0\in L^1(\R^2)\cap H^1(\R^2)\cap W^{1,q}(\R^2),\qquad
			\sqrt{\rho_0}u_0,\ \nabla u_0,\ \wt^\frac{a}{2}\nabla d_0,\ \nabla^2d_0\in L^2,
		\end{equation}
		with 
			\begin{equation}\label{def-x-bar}
			\wt=(\e+|x|^2)^{1/2}\log^{1+\eta_0}(\e+|x|^2),\qquad
			\eta_0\geq -1.
		\end{equation}
Then, there exist absolute constants $c_*,C_*>0$ such that if, for some fixed $e\in\mathbb S^2$,
		\begin{equation}\label{angle}
			\inf_{x\in\R^2}d_0(x)\cdot e\ge-\varepsilon_*,
			\qquad \varepsilon_*=c_*\exp\{-C_*(\frac{E_0}{\mu}+E_0^2)\},
		\end{equation}
		with the initial energy
		\begin{equation}\label{ini-energy}
			E_0=\int_{\R^2}\left(\frac12\rho_0|u_0|^2
			+\frac{\rho_0^\gamma}{\gamma-1}+\frac12|\nabla d_0|^2\right)\dx,
		\end{equation}
		then the Cauchy problem \eqref{system}-\eqref{far} admits a unique
		global strong solution $(\rho\ge0,u,d)$ satisfying that, for any $0<T<\infty$,
		\begin{equation}\label{regularity}
			\begin{cases}
				\rho\in C([0,T]; L^1\cap H^1\cap W^{1,q}),\\
				\wt^a\rho\in L^\infty(0,T; L^1\cap H^1\cap W^{1,q}),\\
				(\sqrt\rho u, \nabla u, \sqrt{t}\nabla u,\sqrt{t}\nabla^2u)\in L^\infty(0,T;L^2),\\
				(\nabla d, \wt^{\frac{a}{2}}\nabla d, \nabla^2d, \sqrt{t}\nabla d_t,\sqrt{t}\nabla^3d)\in L^\infty(0,T; L^2)\\
				
				\nabla u\in L^2(0,T; H^1)\cap L^{\frac{q+1}{q}}(0,T; W^{1,q})\cap L^1(0,T;L^\infty),\\
				\nabla^2 d\in L^2(0,T; H^1)\\
				(\sqrt\rho\,u_t,\ d_t,\ \nabla d_t)\in L^2(0,T; L^2),\\
				\sqrt t\,(\nabla u_t,\nabla^2d_t)\in L^2(0,T; L^2),\quad\sqrt t\,\nabla^2u\in L^2(0,T; L^q) .
			\end{cases}
		\end{equation}
 and
		\begin{align}
			\sup_{t\ge0}\|(d(t)\cdot e)_-\|_\infty
			&\le C_1\exp\{C_2(\frac{E_0}{\mu}+E_0^2)\}\|(d_0\cdot e)_-\|_\infty
			\le\frac14,\label{neg-main}\\
			\int_0^\infty\|\nabla d\|_4^4\dt&\le CE_0^2,\qquad
			\int_0^\infty\|\nabla^2d\|_2^2\dt\le E_0+CE_0^2 .\label{energy-main}
		\end{align}
		Moreover, there exists a continuous function $c\colon(0,\infty)\to\R^2$ such that
		$u(x,t)\to c(t)$ as $|x|\to\infty$. 
	\end{theorem}
	
	\begin{remark}
		Condition \eqref{angle} holds for every initial image contained in
		a closed hemisphere, irrespective of the size of $E$. It also
		admits smooth non-radial directors of arbitrarily large Dirichlet
		energy whose images are contained in no closed hemisphere.
		Indeed, the maps in \eqref{eq:fullcap} have image
		$\{y\in\Sph^2:y_3\ge-\sin\alpha\}$, where $\alpha>0$ can be
		chosen so small that $\sin\alpha\le\varepsilon_*$. 
	\end{remark}
	
	\begin{remark}
		No compatibility condition on the initial acceleration is imposed.
		The far-field condition \eqref{far} concerns the momentum $\rho u$.
		If $\rho_0$ and $d_0$ are even and $u_0$ is odd, uniqueness
		preserves these symmetries. The limit of $u$ at infinity is then
		zero, as in \cite{ZZ}. The non-radial directors in
		\eqref{eq:fullcap} are even.
	\end{remark}
	\begin{remark}
		If $\rho_0,d_0$ are even and
		$u_0$ is odd under $x\mapsto-x$, then $c(t)=0$ for all $t>0$.
	\end{remark}
	
	We now explain the main ideas in the proof of Theorem~\ref{thm:main}.
	The first difficulty is to control the director when its image
	extends beyond the equator. For any fixed time at which
	$d\cdot e\ge-1+\kappa$ in $\R^2$, $0<\kappa\le1$, we prove that
	\[
	\|\nabla d\|_4^4
	\le C_\kappa\|\nabla d\|_2^2
	\|\tau(d)\|_2^2 .
	\]
	The key observation is that the quadratic term in the equation
	for the stereographic projection of $d$ can be estimated by the
	traceless Ericksen stress $S$. In two dimensions, the identity
	$\Div S=\nabla d^{\mathsf T}\tau$ gives a first-order elliptic system for
	the two independent entries of $S$. This yields the above rigidity
	estimate with explicit dependence on the Dirichlet energy.
	
	To apply this estimate for all time, we have to keep the image of
	$d$ away from the pole $-e$. As long as $d\cdot e\ge-1/2$, the
	rigidity estimate and the basic energy identity give
	\[
	\int_0^T\big(\|\nabla u\|_2^2+\|\nabla d\|_4^4\big)\dt
	\le C(E_0/\mu+E_0^2).
	\]
	We divide $[0,T]$ into subintervals on each of which the integral
	is sufficiently small. On such an interval $[a,b]$, the forward
	estimate for $|\nabla d|^2$ and the backward estimate for the
	adjoint of $D_t-\Delta$ give rise to the integral
	\[
	\int_a^t\frac{\dd s}{\sqrt{(s-a)(t-s)}}=\pi,\qquad a<t\le b .
	\]
	Consequently, $\|(d\cdot e)_-\|_\infty$ grows by at most a factor
	of two on $[a,b]$, independently of its length. Iterating over
	at most $1+C(E_0/\mu+E_0^2)$ such intervals gives the exponential
	factor in \eqref{neg-main}. In view of \eqref{angle}, this
	improves the lower bound $-1/2$ to $-1/4$ and closes the
	continuity argument.
	
	The second difficulty is to bound the density for all $\beta>1$.
	Along a particle path $X(t)$ carrying positive density, we have
	\[
	D_t\left(2\mu\log\rho+\frac{\rho^\beta}{\beta}\right)+P=-G,
	\qquad G=(2\mu+\lambda)\Div u-P .
	\]
	Since $P\ge0$, it suffices to estimate the time integral of the
	effective viscous flux $G$ along $X(t)$. Set
	$R=1+\sup_{0\le t\le T}\|\rho(t)\|_\infty$. We localize the
	momentum potential in a ball centered at $X(t)$ and subtract
	from the corrected velocity $v$ in \eqref{pc} its local
	mass-weighted average. The potential then remains bounded even
	when the local mass is arbitrarily small. We choose the radius
	$\ell(t)=(R\sqrt{H(t)})^{-1}$, where $H$ is the modified
	dissipation in \eqref{def-H}. Since
	$\ell'/\ell=-\frac12(\log H)'$, estimate \eqref{log-H} controls
	the terms due to the variation of the radius. We obtain
	\[
	\left|\int_{t_1}^{t_2}G(X(t),t)\dt\right|
	\le C_T R\log(\e+R),\qquad 0\le t_1\le t_2\le T .
	\]
	Consequently, $R^\beta\le C_T(1+R\log(\e+R))$. As
	$R\log(\e+R)=o(R^\beta)$ for every $\beta>1$, this yields the
	desired upper bound on each finite time interval.
	
	\section{Preliminary: Analytic inequalities}\label{sec:appendix}
	
	In this section, we collect some standard inequalities which will be needed in later analysis. 
	
	The following lemma gives the Sobolev and Gagliardo--Nirenberg inequalities in $\mathbb{R}^2$.
	\begin{lemma}
		There exists a universal positive constant $C$ such that the following
		estimates hold for any $p\in(2,+\infty)$:
		\begin{equation}\label{app:large}
			\|f\|_{L^p}\le Cp^{1/2}\|\nabla f\|_{L^{2p/(p+2)}}
		\end{equation}
		for any function $f\in\{f\in L^p\mid\nabla f\in L^{2p/(p+2)}\}$,  and 
		\begin{equation}\label{app:sob}
			\|g\|_{L^p}\le Cp^{1/2}\|g\|_{L^2}^{2/p}\|\nabla g\|_{L^2}^{1-2/p}
		\end{equation}
		for $g\in H^1$.
	\end{lemma}
	
	Next, let $\mathcal H^1(\mathbb R^2)$ and $\mathrm{BMO}(\mathbb R^2)$ stand for the usual
	\textsc{Hardy} and BMO space. Given a function $f,g$ in $\mathbb{R}^2$, define the Jacobian of $(f,g)$ by
	\[\frac{\partial(f,g)}{\partial (x_1,x_2)}\triangleq\partial_1f\partial_2g-\partial_2f\partial_1g=\nabla f\cdot\nabla^\perp g,\]
	where $\nabla^\perp:=(\partial_2,-\partial_1)$, and define the commutator
	\[
	[f,R_iR_j](g)\triangleq fR_i\circ R_j(g)-R_i\circ R_j(fg),\quad i,j=1,2,
	\]
	where $R_i$ is the usual \textsc{Riesz} transform on $\mathbb R^2$: $R_i=(-\Delta)^{-1/2}\partial_i$. The following properties of the Jacobian $J(f,g)$ and  commutator $[f,R_iR_j](g)$ will be useful for our analysis. These properties are due to Coifman, Lions, Meyer, and Semmes \cite{coifman1993}, Fefferman and Stein \cite{Feff-Stein}, John and Nirenberg \cite{John},  Coifman, Rochberg, and Weiss
	\cite{CRW} and Coifman and Meyer \cite{coifman1975}.
	\begin{lemma}
		Let $f,g\in \dot{H}^1(\mathbb{R}^2)$. Then,
		\begin{equation}\label{Jacob-H1}
			\|\nabla f\cdot\nabla^\perp g\|_{\mathcal H^1}\leq C\|\nabla f\|_{L^2}\|\nabla g\|_{L^2}.
		\end{equation}
		Moreover, for any $b\in \dot{H}^1(\mathbb{R}^2)$, 
		\begin{equation}\label{eq:jacobian}
			|\langle b, \nabla f\cdot\nabla^\perp g\rangle|\leq C\|b\|_{\mathrm{BMO}}\|\nabla f\cdot\nabla^\perp g\|_{\mathcal{H}^1}\leq C\|\nabla b\|_{L^2}\|\nabla f\|_{L^2}\|\nabla g\|_{L^2}.
		\end{equation}
	\end{lemma}
	\begin{lemma}\label{lem:2.6}
		Let $f,g\in C_0^\infty(\mathbb R^2)$. Then for $p\in(1,\infty)$, there is $C(p)$ such that
		\begin{equation}\label{eq:comm0}
			\|[b,R_iR_j](f)\|_{L^p}\le C(p)\|b\|_{\mathrm{BMO}}\|f\|_{L^p}\leq C(p)\|\nabla b\|_2\|f\|_p.
		\end{equation}
		Moreover, for $q_i\in(1,\infty)$ $(i=1,2,3)$ with $q_1^{-1}=q_2^{-1}+q_3^{-1}$, there is a
		$C$ depending only on $q_i$ $(i=1,2,3)$ such that
		\begin{equation}\label{nab-comm-est}
			\|\nabla[b,R_iR_j](f)\|_{L^{q_1}}\le C\|\nabla b\|_{L^{q_2}}\|f\|_{L^{q_3}}.
		\end{equation}
	\end{lemma}
	\begin{lemma}
		For $1<p<\infty$,
		\begin{equation}\label{app:cz}
			\|\nabla v\|_p\le C_p\big(\|\Div v\|_p+
			\|\nabla^\perp v\|_p\big).
		\end{equation}
	\end{lemma}
		The following weighted $L^p$-bounds for elements of the Hilbert space
	\[
	\widetilde D^{1,2}(\mathbb R^2)\triangleq
	\{v\in H^1_{\mathrm{loc}}(\mathbb R^2)\mid\nabla v\in L^2(\mathbb R^2)\}
	\] will be used later.
	\begin{lemma}\label{lem:weighted-v}
		Let $\wt$ be as in \eqref{def-x-bar}. For $\gamma>1$, assume that
		$\rho\in L^1(\mathbb R^2)\cap L^\infty(\mathbb{R}^2)$ is a nonnegative function such that
		\begin{equation}\label{weight-rho}
			\int_{B_{N_1}}\rho\,dx\ge M_1,\qquad \int\rho^\gamma\,dx\le M_2,\qquad
			\int\rho\bar x^a\,dx\le M_3
		\end{equation}
		for positive constants $M_i$ $(i=1,\ldots,3)$, $a\in(1,2)$, and $N_1\ge1$. Then there is a positive constant $C$ depending only on $M_i$ $(i=1,\ldots,3)$, $N_1$, $a$, $\gamma$, and $\eta_0$ such that every $v\in\widetilde D^{1,2}(\mathbb R^2)$ satisfies
		\begin{equation}\label{weighted-v}
			\|v\wt^{-4/p}\|_p\le C\sqrt p\,(\|\sqrt\rho\,v\|_2+\|\nabla v\|_2),
		\end{equation}
		and
		\begin{equation}\label{rho-v-p}
						\|\rho v\|_p\le C\sqrt pR(\|\sqrt\rho\,v\|_2+\|\nabla v\|_2)
		\end{equation}
		with $R:=1+\|\rho\|_{L^\infty}$.
	\end{lemma}
	
	\begin{proof}
		For a bounded set $B$ of positive measure write
		$v_B=|B|^{-1}\int_B v\dx$. Taking $B=B_{N_T}$ and using
		\eqref{eq:moment-mass} and the Sobolev--Poincar\'e inequality, we have
		\begin{align*}
			\frac14 M_0|v_B|
			&\le \left|\int_B\rho v\dx-\int_B\rho(v-v_B)\dx\right|\\
			&\le \|\rho\|_1^{1/2}\|\sqrt\rho\,v\|_2+
			\|\rho\|_\gamma\|v-v_B\|_{L^{\gamma/(\gamma-1)}(B)}\\
			&\le C_T\big(\|\sqrt\rho\,v\|_2+\|\nabla v\|_{L^2(B)}\big),\\
			\|v\|_{L^2(B)}
			&\le \|v-v_B\|_{L^2(B)}+|B|^{1/2}|v_B|
			\le C_T\|\sqrt\rho\,v\|_2+\|\nabla v\|_2.
		\end{align*}
		Here $\frac{\gamma}{\gamma-1} <\infty$ .
		
		For $j\ge0$ let
		\[
		A_j=\{2^j<|x|<2^{j+1}\},\qquad
		A_j^*=\{2^j<|x|<2^{j+2}\}.
		\]
		Extend $v$ periodically when an annulus meets the edge of the square.
		To keep track of the dependence on $p$, consider on $A_0$ the function
		$v(2^j y)-v_{A_j}$. It has mean zero and
		\[
		\int_{A_0}|\nabla_y v(2^jy)|^2\dd y
		=2^{2j}\int_{A_0}|(\nabla v)(2^jy)|^2\dd y
		=\int_{A_j}|\nabla v(x)|^2\dx .
		\]
		By the extension theorem on $A_0$ and Poincar\'e's inequality, it
		has an extension $g_j$ supported in a fixed square $Q_4$ with
		\[
		\|g_j\|_{H^1(Q_4)}
		\le C\|v(2^j\,\cdot)-v_{A_j}\|_{H^1(A_0)}
		\le C\|\nabla v\|_{L^2(A_j)}.
		\]
		Applying \eqref{app:large} to $g_j-(g_j)_{Q_4}$ and adding the mean,
		we obtain
		\begin{align*}
			\left(\frac1{|A_j|}\int_{A_j}|v-v_{A_j}|^p\dx\right)^{1/p}
			&=|A_0|^{-1/p}\|g_j\|_{L^p(A_0)}\\
			&\le C\sqrt p\,\|g_j\|_{H^1(Q_4)}
			\le C\sqrt p\,\|\nabla v\|_{L^2(A_j)} .
		\end{align*}
		The same extension on $\|\sqrt\rho\,\dot u\|_2$ yields
		$\|v\|_{L^p(\|\sqrt\rho\,\dot u\|_2)}\le C_T\sqrt p\,\|\sqrt\rho\,v\|_2+\|\nabla v\|_2$.
		
		Since $A_j$ and $A_{j+1}$ lie in $A_j^*$, we also have
		\begin{align*}
			|v_{A_j}-v_{A_{j+1}}|
			&\le \big(|A_j|^{-1/2}+|A_{j+1}|^{-1/2}\big)
			\|v-v_{A_j^*}\|_{L^2(A_j^*)}\\
			&\le C2^{-j}2^j\|\nabla v\|_{L^2(A_j^*)}.
		\end{align*}
		The $A_i^*$, $0\le i<j$, overlap at most twice. Consequently
		\begin{align*}
			|v_{A_j}|
			&\le |A_0|^{-1/2}\|v\|_{L^2(B)}
			+C\sqrt j\left(\sum_{i=0}^{j-1}
			\|\nabla v\|_{L^2(A_i^*)}^2\right)^{1/2}\\
			&\le C_T(1+\sqrt j)\|\sqrt\rho\,v\|_2+\|\nabla v\|_2.
		\end{align*}
		On the plane the same sum is bounded using the overlap alone.
		As $r^{-4}\le C2^{-4j}$ on $A_j$, it follows that
		\begin{align*}
			\int r^{-4}|v|^p\dx
			&\le C\|v\|_{L^p(\|\sqrt\rho\,\dot u\|_2)}^p
			+C\sum_{ A_j }2^{-4j}
			\int_{A_j}|v|^p\dx\\
			&\le (C_T\|\sqrt\rho\,v\|_2+\|\nabla v\|_2)^p
			\left(p^{p/2}+\sum_{j\ge0}2^{-2j}(\sqrt p+\sqrt j)^p\right).
		\end{align*}
		The estimate
		\[
		\sup_{s\ge0}2^{-s}s^{p/2}
		=\left(\frac{p}{2\e\log 2}\right)^{p/2},\qquad
		\sum_{j\ge0}2^{-2j}j^{p/2}
		\le 2\left(\frac{p}{2\e\log 2}\right)^{p/2}
		\]
		proves the first inequality of \eqref{weighted-v} after taking the
		$p$th root.
		
		For $0<\sigma<1$, 
		\begin{equation}\label{eq:factor}
			\rho v=(\rho \wt^a)^\sigma(v\wt^{-a\sigma})\rho^{1-\sigma}.
		\end{equation}
		Choose $\sigma=  \frac{4}{p(4+p)}$. Then
		\[
		\frac1p=\sigma+\frac{a\sigma}{4},\qquad
		\frac4{a\sigma}=\frac{4+a}{a}p>2 .
		\]
		By H\"older's inequality, \eqref{eq:moment-mass} and the first part,
		\begin{align*}
			\|\rho v\|_p
			&\le\|\rho \wt^a\|_1^\sigma
			\|v\wt^{-a\sigma}\|_{4/(a\sigma)}\|\rho\|_\infty^{1-\sigma}\\
			&\le C_T\sqrt{4/(a\sigma)}\,R^{1-\sigma}\|\sqrt\rho\,v\|_2+\|\nabla v\|_2
			\le C_T\sqrt p\,R\,\|\sqrt\rho\,v\|_2+\|\nabla v\|_2.
		\end{align*}
	\end{proof}
	
	\section{Coercivity and propagation of the geometric condition}
	\label{sec:geom}
	
	We first show how the tension field $\tau(d)$ controls the second derivatives
	of maps into a fixed subset of the target sphere.
	We then prove that the director remains in that subset, with a quantitative
	bound on the negative part of its height. The second step is necessary
	because a negative constant is in general not a subsolution of the height
	equation.
	
	\subsection{An estimate for maps omitting a spherical cap}
	
	The following variant of the
	rigidity estimate in \cite{LLZ} gives the dependence on the Dirichlet
	energy explicitly. Its proof uses the first order system for the Hopf
	differential, as in \cite{Topping,DHW}.
	
	\begin{lemma}\label{lem:rigid}
		Suppose that $d\colon\mathbb R^2\to\mathbb S^2$ and 
		\begin{equation}\label{geom-cond}
			d\cdot e\ge -1+\kappa\quad\text{a.e. in }\mathbb R^2
		\end{equation}
		for some $e\in\mathbb S^2$ and $0<\kappa\le1$. Then
		\begin{align}
			\|\nabla^2d\|_2^2&=\|\tau(d)\|_2^2+\|\nabla d\|_4^4.\label{eq:orthog}\\
			\|\nabla d\|_4^4
			&\le C_\kappa\|\nabla d\|_2^2\|\tau(d)\|_2^2,\label{eq:rigidity}
		\end{align}
	where $\tau(d)=\Delta d+|\nabla d|^2 d$.
	\end{lemma}
	
	\begin{proof}
		First,the fact that  $|d|=1$ implies
		\[
		d\cdot\Delta d=-|\nabla d|^2, \quad d\cdot (\Delta d+|\nabla d|^2 d)=0.
		\]
		Integration by parts gives that 
		\[
		\|\nabla^2d\|_2=\|\Delta d\|_2,
		\]
		So, we have 
		\[
		\| \Delta d+|\nabla d|^2 d \|_2^2 = \|\Delta d\|_2 - \|\nabla d\|_4^4,
		\]
		which leading to \eqref{eq:orthog}.
		
		Since $ \partial_i d \cdot d=0$, differentiation gives
		\[
		(\Div S)_i=\partial_i d \cdot\Delta d=\partial_i d \cdot (\Delta d+|\nabla d|^2 d).
		\]
		It is also obvious that $S_{11}=-S_{22}$ and $S_{12}=S_{21}$.
		
		Set $S_{11}=-S_{22}=g_1$ and  $S_{12}=S_{21}=g_2$, then 
		\[
		\partial_1 g_1+\partial_2 g_2=\partial_1 d \cdot (\Delta d+|\nabla d|^2 d),\qquad
		\partial_1 g_2-\partial_2 g_1=\partial_2 d \cdot (\Delta d+|\nabla d|^2 d).
		\]
		Applying  \(\partial_1,\partial_2\) to the first and second equality respectively,then 
		substraction gives 
		\[
		\Delta g_1 = \partial_1 (\partial_1 d \cdot (\Delta d+|\nabla d|^2 d)) - \partial_2(\partial_2 d \cdot (\Delta d+|\nabla d|^2 d)).
		\]
		That means 
		\[
		\nabla g_1 = \nabla \Delta^{-1} \partial_1 (\partial_1 d \cdot (\Delta d+|\nabla d|^2 d)) -
		\nabla \Delta^{-1} \partial_2 (\partial_2 d \cdot (\Delta d+|\nabla d|^2 d)),
		\]
		then Calderón–Zygmund inequalities gives 
		\[
		\|  \nabla g_1  \|_{L^p} \leq C_p  \|  \partial_1 d \cdot (\Delta d+|\nabla d|^2 d) \|_{L^p} 
		\leq C_p  \|  \nabla d \cdot (\Delta d+|\nabla d|^2 d) \|_{L^p} .
		\]
		By same caculation to \(g_2\), we have 
		\begin{equation}\label{g1g2-estimate}
			\|  \nabla g_1  \|_{L^p} + \|  \nabla g_2 \|_{L^p} \leq C_p  \|  \nabla d \cdot (\Delta d+|\nabla d|^2 d) \|_{L^p}.
		\end{equation}
		Combine \eqref{g1g2-estimate} and the fact
		\[
		|\nabla S|^2 = 2|\nabla g_1|^2 + 2|\nabla g_2|^2,
		\]
		we have 
		\begin{equation}\label{nablaS-estimate}
			\|  \nabla S \|_{L^p} \leq C_p  \|  \nabla d \cdot (\Delta d+|\nabla d|^2 d) \|_{L^p}.
		\end{equation}
		The Sobolev inequality, and H\"older's inequality yield
		\begin{equation}\label{S-L4-estimate}
			\|S\|_4\le C\|\nabla S\|_{4/3}
			\le C\|\nabla d \cdot (\Delta d+|\nabla d|^2 d) \|_{4/3}
			\le C \| \nabla d \|_{L^4} \|\tau(d)\|_2.
		\end{equation}
		By Cauchy–Schwarz inequlities and definition of \(S\),
		\begin{equation}\label{S-express}
			\begin{aligned}
				|S|^2 &= 2{g_1}^2+2{g_2}^2\\
				&=\frac12(|\partial_1 d|^2-| \partial_2 d |^2)^2
				+2(\partial_1 d\cdot \partial_2 d)^2\\
				&\leq \frac12(|\partial_1 d|^2-| \partial_2 d |^2)^2
				+2|\partial_1 d|^2 | \partial_2 d |^2\\
				&=\frac12(|\partial_1 d|^2+|\partial_2 d|^2)^2 =\frac12|\nabla d|^4.
			\end{aligned}
		\end{equation}
		By \eqref{S-express}, we have 
		\begin{equation}\label{S-L1-estimate}
			\|S\|_{L^1}
			\leq C\int_\Omega|\nabla d |^2\,dx
			=C\|\nabla d\|_2^2.
		\end{equation}
		Interpolation inequalities, \eqref{S-L1-estimate} and \eqref{S-L4-estimate} gives
		\begin{equation}\label{eq:hopf}
			\|S\|_2 \leq C\|S\|_1^{1/3}\|S\|_4^{2/3} 
			\le C \|\nabla d\|_2^{2/3}\|\tau(d)\|_2^{2/3}\|\nabla d\|_4^{2/3},
		\end{equation}
		Then, we ready to prove \eqref{eq:rigidity}.
		Without loss of generality, we set $e=(0,0,1)$ and 
		\[
		s=1+d_3, \quad d'=(d_1,d_2), \quad z=\frac{d'}{s}.
		\]
		Then by \(|d| = 1\), simple caculation gives 
		\begin{equation}\label{s-z-relation}
			\begin{aligned}
				s= \frac{2}{1+|z|^2}, \quad \partial_i s= -s^2 z \cdot \partial_i z,  \quad (\nabla d)^{\mathsf T}(\nabla d)=s^2(\nabla z)^{\mathsf T}(\nabla z).
			\end{aligned}
		\end{equation}
		Considering that \eqref{geom-cond}  gives $s\ge\kappa$,  we also have 
		\begin{equation}\label{zkappa}
			|z|^2\le \frac{2-\kappa}{\kappa}.
		\end{equation}
		We denote that 
		\[
		(\Delta d+|\nabla d|^2 d)' = \left( \Delta d_1+|\nabla d|^2 d_1 ,\Delta d_2+|\nabla d|^2 d_2 \right)^{\mathsf T}.
		\]
		By using \eqref{s-z-relation} ,we can write
		\begin{equation}\label{d1d2-tau}
			(\Delta d+|\nabla d|^2 d)' = \Delta(sz) + |\nabla d|^2 sz.
		\end{equation}
		and 
		\begin{equation}\label{d3-tau}
			(\Delta d_3+|\nabla d|^2 d_3)= \Delta(s) + |\nabla d|^2 (s-1).
		\end{equation}
		Then \eqref{d1d2-tau} sbstracting \(z\)\eqref{d3-tau}, we obtain that
		\begin{equation}\label{taud1d2-taud3}
			\begin{aligned}
				&(\Delta d+|\nabla d|^2 d)'-z(\Delta d_3+|\nabla d|^2 d_3)\\
				\quad&=\Delta(sz)+|\nabla d|^2 sz-z\Delta s-|\nabla d|^2 z(s-1)\\
				\quad&=\Delta(sz)-z\Delta s+|\nabla d|^2 z.
			\end{aligned}
		\end{equation}
		By directly caculating, we have 
		\[
		\Delta(sz)-z\Delta s
		=s\Delta z+2\sum_{i=1}^2\partial_i s\partial_i z.
		\]
		Plugging above into \eqref{taud1d2-taud3} and using \eqref{s-z-relation}, we obtain 
		\begin{equation}\label{taud1d2-taud3-sz}
			\begin{aligned}
				&(\Delta d+|\nabla d|^2 d)'-z(\Delta d_3+|\nabla d|^2 d_3) = s\Delta z+2\sum_{i=1}^2\partial_i s\partial_i z+|\nabla d|^2 z\\
				&= s\Delta z  -2 s^2\sum_{i=1}^2
				(z\cdot\partial_i z)\partial_i z  +|\nabla d|^2 z= s\Delta z-2s^2\sum_{i=1}^2
				(\partial_i z\otimes\partial_i z)z    +|\nabla d|^2 z\\		
				&= s\Delta z   - 2s^2 (\nabla z) (\nabla z)^{\mathsf T} +|\nabla d|^2 z.
			\end{aligned}
		\end{equation}
		Then applying trace operator to \(   (\nabla d)^{\mathsf T}(\nabla d)=s^2(\nabla z)^{\mathsf T}(\nabla z) \), one has 
		\begin{equation}\label{nablad-nablaz}
			|\nabla d|^2  = s^2 |\nabla z|^2.
		\end{equation}
		Combing \eqref{taud1d2-taud3-sz} and \eqref{nablad-nablaz}, we derive that
		\begin{equation}
			s\Delta z
			=(\Delta d+|\nabla d|^2 d)'-z(\Delta d_3+|\nabla d|^2 d_3)+s^2(2(\nabla z) (\nabla z)^{\mathsf T}-|\nabla z|^2I_2)z.
		\end{equation}
		That means 
		\begin{equation}\label{eq:stereo}
			\Delta z=\frac{(\Delta d+|\nabla d|^2 d)'-z(\Delta d_3+|\nabla d|^2 d_3)}{s}
			+s(2(\nabla z) (\nabla z)^{\mathsf T}-|\nabla z|^2I_2)z.
		\end{equation}
		Because of \eqref{definition-S}, \eqref{s-z-relation}  and \eqref{nablad-nablaz}, we have  
		\[
		|2(\nabla z)(\nabla z)^{\mathsf T}-|\nabla z|^2 I_2|
		=|2(\nabla z)^{\mathsf T}(\nabla z)-|\nabla z|^2 I_2|=2s^{-2}|S|.
		\]
		Combine above and \eqref{eq:stereo}, then using \eqref{zkappa}, we obtain that
		\begin{equation}\label{laplacez}
			\|\Delta z\|_2\le  C \left\|\frac{1+|z|}{s}\right\|_\infty \| \Delta d+|\nabla d|^2 d \|_2 +2\left\|\frac{|z|}{s}\right\|_\infty\|S\|_2  \leq    C_\kappa(\|\tau(d)\|_2+\|S\|_2).
		\end{equation}
		Then simple caculation gives 
		\[
		\partial_i z
		=\frac{\partial_i d'}s-\frac{d'}{s^2}\partial_i s.
		\]
		and 
		\[
		\begin{aligned}
			\partial_{ij}z
			={}&\frac{\partial_{ij}d'}s
			-\frac{\partial_i d'\partial_js}{s^2}
			-\frac{\partial_j d'\partial_is}{s^2}\\
			&-\frac{d'\partial_{ij}s}{s^2}
			+\frac{2d'\partial_i s\partial_j s}{s^3}.
		\end{aligned}
		\]
		Then by \(s\geq \kappa\) we have 
		\begin{equation}\label{nabulaz-nabulad-2}
			|\nabla z| \leq C_\kappa |\nabla d|,\quad  |\nabla^2z|
			\leq C_\kappa\left(|\nabla^2d|+|\nabla d|^2\right).
		\end{equation}
		Define that \(\eta_R(x) \in C_c^\infty(\mathbb{R}^2)\) , \( 0 \leq \eta_R(x) \leq 1 \) ,
		\[
		\eta_R \equiv 1  \enspace \text{on}  \enspace B_R, \enspace  \text{supp} \eta_R \subset B_{2R},\enspace 	|\nabla \eta_R| \leq \frac{C}{R}.
		\]
		Then integration by parts gives 
		\[
		\begin{aligned}
			\int_{\mathbb R^2}\eta_R|\nabla z|^4\,dx &=\int_{\mathbb R^2} \eta_R|\nabla z|^2 \partial_i z\cdot\partial_i z\,dx=-\int_{\mathbb R^2} z\cdot\partial_i
			\left(\eta_R|\nabla z|^2\partial_i z\right)\,dx\\
			&=-\int_{\mathbb R^2}
			\eta_R z\cdot
			\operatorname{div}(|\nabla z|^2\nabla z)\,dx
			-\int_{\mathbb R^2}
			\partial_i\eta_R\,|\nabla z|^2
			z\cdot\partial_i z\,dx\\
			&=:{} I_1+I_2.
		\end{aligned}
		\]
		Then by Cauchy inequality, we have 
		\[
		\begin{aligned}
			|I_2| &\leq\int_{\mathbb R^2}
			|\nabla\eta_R||z||\nabla z|^3\,dx \leq\frac CR
			\int_{B_{2R}\setminus B_R}
			|z||\nabla z|^3\,dx\\
			&\leq\frac CR\|z\|_\infty
			\int_{B_{2R}\setminus B_R}
			|\nabla z|^3\,dx \leq\frac CR\|z\|_\infty
			\int_{\mathbb R^2}|\nabla z|^3\,dx\\
			&\leq \frac CR\|z\|_\infty\|\nabla z\|_2 \|\nabla z\|_4^2.
		\end{aligned}
		\]
		Simliarly,
		\[
		\begin{aligned}
			|I_1|
			&\leq C\int_{\mathbb R^2}
			\eta_R|z||\nabla z|^2|\nabla^2z|\,dx \leq C\|z\|_\infty
			\int_{\mathbb R^2}|\nabla z|^2|\nabla^2z|\,dx\\
			&\leq C\|z\|_\infty
			\|\nabla z\|_4^2\|\nabla^2z\|_2.
		\end{aligned}
		\]
		Combine \( I_1  \) and \(I_2\),  then let \(R \to \infty\) gives
		\begin{equation}\label{zL4-Deltaz}
			\begin{aligned}
				\|\nabla z\|_4^4 & 
				\le C\|z\|_\infty\|\nabla z\|_4^2\|\nabla^2z\|_2.
			\end{aligned}
		\end{equation}
		Considering  $s\le2$ and using \eqref{zkappa}, \eqref{laplacez} , we conclude that
		\begin{equation}\label{nablad-L4}
			\begin{aligned}
				\|\nabla d\|_4^2 &\leq 4\|\nabla z\|_4^2 \leq C  \|z\|_\infty^{\frac{1}{2}}  \|\nabla^2 z\|_2\\
				&\leq C_\kappa\|\Delta z\|_2 \leq  C_\kappa(\|\tau(d)\|_2+\|S\|_2).
			\end{aligned}
		\end{equation}
		Considering \eqref{eq:hopf} and applying Young's inequality to \eqref{nablad-L4}, one can derive 
		\begin{equation}\label{nablad-L4-2}
			\begin{aligned}
				\|\nabla d\|_4^4 & \leq C_\kappa (1+ \|\nabla d\|_2 )^2 \|\tau(d)\|_2^2 .
			\end{aligned}
		\end{equation}
		Then we consider two cases: \(\|\nabla d\|_2 \geq \delta\) and \(\|\nabla d\|_2 < \delta\),
		where \(0< \delta (\kappa)<1\) will be choosen later.
		
		\textbf{(i):when \(\|\nabla d\|_2 \geq \delta\).}
		Because of \( 1+\|\nabla d\|_2 \leq\left(1+\frac1\delta\right)\|\nabla d\|_2 , \) we have that
		\[
		\begin{aligned}
			\|\nabla d\|_4^4 
			\leq C_\kappa
			\left(1+\frac1\delta\right)^2\|\nabla d\|_2 ^2\|\tau(d)\|_2^2  \leq C_\kappa \|\nabla d\|_2 ^2\|\tau(d)\|_2^2.
		\end{aligned}
		\]
		
		\textbf{(ii):when \(\|\nabla d\|_2 < \delta\).} Using Gagliardo–Nirenberg's inequality,
		we have 
		\[
		\| \nabla d \|_4^4
		\leq C\|\nabla d\|_2^2\|\nabla^2 d\|_2^2.
		\]
		Considering above and  \eqref{eq:orthog},  we obtain that 
		\[
		\begin{aligned}
			\| \nabla d \|_4^4
			&\leq C_0 \|\nabla d\|_2^2\|\nabla^2 d \|_2^2\\
			&=C_0\|\nabla d\|_2^2(\|\tau(d)\|_2^2+\| \nabla d \|_4^4)\\
			&=C_0\|\nabla d\|_2^2\|\tau(d)\|_2^2+C_0\|\nabla d\|_2^2 \| \nabla d \|_4^4.
		\end{aligned}
		\]
		Choose \(\delta = \frac{1}{\sqrt{2C_0}}\), we get the same conclusion of (i).
		So  we proves \eqref{eq:rigidity}.
	\end{proof}
	
	\begin{remark}\label{rem:sharp}
		The power of $\|\nabla d\|_2$ in \eqref{eq:rigidity} is optimal for
		large Dirichlet energy. Take $\chi\in C_c^\infty(\R^2)$ nonconstant,
		$d=(\cos(N\chi),\sin(N\chi),0)$ and $e=(0,0,1)$. Then
		\begin{align*}
			\partial_i d&=N\partial_i\chi\,(-\sin(N\chi),\cos(N\chi),0),\\
			\Delta d&=N\Delta\chi\,(-\sin(N\chi),\cos(N\chi),0)
			-N^2|\nabla\chi|^2d,\\
			\frac{\|\nabla d\|_4^4}{\|\Delta d+|\nabla d|^2d\|_2^2}
			&=N^2\frac{\|\nabla\chi\|_4^4}{\|\Delta\chi\|_2^2}
			=\frac{\|\nabla\chi\|_4^4}{\|\nabla\chi\|_2^2\|\Delta\chi\|_2^2}
			\|\nabla d\|_2^2 .
		\end{align*}
		In contrast, consider the inverse stereographic projection
		$d=(2x_1,2x_2,|x|^2-1)/(1+|x|^2)$. Differentiating gives
		\[
		\begin{aligned}
			\partial_i d\cdot\partial_j d
			&=\frac{4\delta_{ij}}{(1+|x|^2)^2},\qquad
			\Delta d=-\frac{8d}{(1+|x|^2)^2},\\
			\int_{\R^2}|\nabla d|^4\dx&=128\pi\int_0^\infty
			\frac{r\dd r}{(1+r^2)^4}=\frac{64\pi}{3}.
		\end{aligned}
		\]
		The tension field vanishes identically. This example precludes
		\eqref{eq:rigidity} for unrestricted maps on the plane. The example
		alone gives no blow-up criterion for \eqref{system}.
	\end{remark}
	
	\subsection{Propagation by an adjoint estimate}
	
	All spatial integrals in this subsection are over \(\mathbb{R}^2\). Define
	\[
	E (t)=\int
	\left(\frac12\rho|u|^2+\frac{\rho^\gamma}{\gamma-1}
	+\frac12|\nabla d|^2\right)\dx,\qquad
	m(t)=\|(d(t)\cdot e)_-\|_\infty ,
	\]
	where $s_-=\max\{-s,0\}$. 
	
	\begin{proposition}\label{prop:geometry}
		Let $(\rho,u,d)$ be a smooth solution of \eqref{system} on
		$\R^2\times[0,T]$ satisfying \eqref{regularity}, 
		$\rho\ge0$, $|d|=1$. For a suitable
		choice of $c_*,C_*$ in \eqref{angle}, $m(0)\le2\varepsilon_*$ implies
		\begin{equation}\label{eq:negpart}
			\sup_{0\le t\le T}m(t)
			\le C_1\exp\{C_2(E_0/\mu+E_0^2)\}\,m(0)\le\frac14 .
		\end{equation}
		Moreover,
		\begin{equation}\label{eq:geo}
			\begin{aligned}
				&\int_0^T\|\nabla d\|_4^4\dt\le CE_0^2,\qquad
				\int_0^T\|\nabla^2d\|_2^2\dt\le2E_0+CE_0^2,\\
				&\int_0^T\big(\|\nabla u\|_2^2+\|\nabla d\|_4^4 \big)\dt
				\le 1+C(E_0/\mu+E_0^2).
			\end{aligned}
		\end{equation}
	\end{proposition}
	
	\begin{proof}
		We first give basic energy estimate. See Lemma 3.1 in   \cite{ZZ} for caculation detail.
		Multiplying the \(\eqref{system}_2, \eqref{system}_3 \) by $u, -4(\Delta d+|\nabla d|^2d)$  and integrating, we get 
		\begin{equation}\label{eq:basic}
			\begin{aligned}
				E(t)&+\int_0^t\!\!\int\big(\mu|\nabla u|^2+
				(\mu+\lambda)|\Div u|^2\big)\dx\dd s\\
				&+\int_0^t\|\Delta d+|\nabla d|^2d\|_2^2\dd s
				= E_0.
			\end{aligned}
		\end{equation}
		and a constant \(N_T\) depened on \(T\) and initial data, that 
		\begin{equation}\label{eq:moment-mass}
			\sup_{t\le T}\int \rho \wt^a \dx\le C_T,\qquad
			\inf_{t\le T}\int_{B_{N_T}}\rho\dx\ge M_0/4 .
		\end{equation}
		Then we carry out a classical bootstrap argument to prove that upper bounds on \(m(t)\) propagate over \([0,T]\).
		
		Suppose $\sup_{0\le t\le T'}m(t)\le1/2$ for some $T'\le T$. By \eqref{eq:basic},
		\begin{align*}
			\sup_{0\le t\le T'}\|\nabla d\|_2^2&\le4E_0,\qquad
			\int_0^{T'}\|\nabla u\|_2^2\dt\le2 \frac{E_0}{\mu},\\
			\int_0^{T'}\|\nabla d\|_4^4\dt
			&\le C\sup_{t\le T'}\|\nabla d\|_2^2
			\int_0^{T'}\|\Delta d+|\nabla d|^2d\|_2^2\dt \le C(4E_0)(2E_0)+C(4E_0)^2\le CE_0^2.
		\end{align*}
		Using \eqref{eq:orthog}  we obtain
		\begin{align*}
			&\int_0^{T'}\|\nabla^2d\|_2^2\dt
			=\int_0^{T'}\big(\|\Delta d+|\nabla d|^2d\|_2^2+
			\|\nabla d\|_4^4\big)\dt
			\le2E_0+CE_0^2,\\
			&\int_0^{T'}(\|\nabla u\|_2^2+\|\nabla d\|_4^4)\dt
			\le C(\frac{E_0}{\mu}+E_0^2).
		\end{align*}
		
		Then we make a forward estimate starting at an arbitrary time. 
		Differentiating the director equation with respect to $x_i$ gives
		\begin{equation}\label{geo:differentiated}
			(D_t-\Delta)\partial_i d
			=2\sum_j(\partial_j d\cdot\partial_{ij}d)d
			+|\nabla d|^2\partial_i d-\sum_j\partial_i u_j\,\partial_jd .
		\end{equation}
		Testing \eqref{geo:differentiated} with \(4 |\nabla d|^2 \nabla d \) and integrate the result, we have 
		\begin{align*}
			&\frac{\dd}{\dd t}\|\nabla d\|_4^4
			+2\|\nabla(|\nabla d|^2)\|_2^2
			+4\int|\nabla d|^2|\nabla^2d|^2\dx\\
			&=\int(\Div u)|\nabla d|^4\dx+4\int|\nabla d|^6\dx
			-4\sum_{i,j}\int|\nabla d|^2\partial_i u_j\,\partial_i d\cdot\partial_jd\dx\\
			&\le C\big(\|\nabla u\|_2+\|\nabla d\|_4^2\big)
			\big\||\nabla d|^2\big\|_4^2 .
		\end{align*}
		For any $f\in H^1 $, \eqref{app:large} at exponent $4$ gives
		\begin{equation}\label{eq:gn-tor}
			\|f\|_4^2\le C\|f\|_2\|\nabla f\|_2 .
		\end{equation}
		Inserting $f=|\nabla d|^2$ and applying the Young inequality, we find
		\begin{align*}
			&(\|\nabla u\|_2^2+\|\nabla d\|_4^4 \big)\|\nabla d\|_4^4\\
			&\qquad\leq C\big(\|\nabla u\|_2+\|\nabla d\|_4^2\big)
			\|\nabla d\|_4^2\big(\|\nabla(|\nabla d|^2)\|_2\big)\\
			&\qquad\le\|\nabla(|\nabla d|^2)\|_2^2+
			C\big(\|\nabla u\|_2^2+\|\nabla d\|_4^4 \big)\|\nabla d\|_4^4.
		\end{align*}
		Thus
		\begin{equation}\label{eq:A}
			\begin{aligned}
				&\frac{\dd}{\dd t}\|\nabla d\|_4^4
				+\|\nabla(|\nabla d|^2)\|_2^2
				+4\big\||\nabla d||\nabla^2d|\big\|_2^2\\
				&\qquad\le C\big(\|\nabla u\|_2^2+\|\nabla d\|_4^4 \big)
				\|\nabla d\|_4^4 .
			\end{aligned}
		\end{equation}
		Fix $0\le a<b\le T'$ such that
		\begin{equation}\label{geo:small}
			\int_a^b(\|\nabla u\|_2^2+\|\nabla d\|_4^4 )\dt\le\delta,\qquad
			0<\delta<1 .
		\end{equation}
		For $a\le r<s\le b$, \eqref{eq:A} implies
		\[
		\|\nabla d(s)\|_4^4
		\le\|\nabla d(r)\|_4^4\exp\left(C\int_r^s
		(\|\nabla u\|_2^2+\|\nabla d\|_4^4 )\dt\right)
		\le e^{C\delta}\|\nabla d(r)\|_4^4 .
		\]
		Integrating in $r$ and taking a square root give a bound independent
		of $\|\nabla d(a)\|_4$,
		\begin{equation}\label{eq:Vpoint}
			\big\||\nabla d(s)|^2\big\|_2
			\le\left(\frac{e^{C\delta}}{s-a}\int_a^s\|\nabla d(r)\|_4^4\dd r\right)^{1/2}
			\le\frac{e^{C\delta}\sqrt\delta}{\sqrt{s-a}} .
		\end{equation}
		Because  we want to control
		\(m(t)=\|(d(t)\cdot e)_-\|_{L^\infty}.\)
		By the \(L^1\)-\(L^\infty\) duality, we just need to control that 
		\[
		m(t)
		=\sup_{\substack{g\ge 0,\ \|g\|_{L^1}=1}}
		\left(-\int (d(t)\cdot e)\,g(x)\,dx\right)_+.
		\]
		for any test function \(g\). So we apply a classical backward test function method.
		Denote that \(h=d \cdot e\), then \(\eqref{system}_3\) gives
		\(h_s = \Delta h - u\cdot \nabla h + |\nabla d|^2 h.\)
		Set
		\(\varphi(s) = q(t-s),\)
		and we require \(\varphi\) to satisfy
		\[
		\varphi_s = -\Delta \varphi - \operatorname{div}(u\varphi)
		\]
		to cancel the convection and diffusion terms completely.
		That is to say, after integration by parts,
		\[
		\begin{aligned}
			\frac{d}{ds}\int h\varphi\,dx&= \int \big(\Delta h - u\cdot\nabla h\big)\varphi\,dx\\
			&- \int h\big(-\Delta \varphi - \operatorname{div}(u\varphi)\big),dx
			- \int |\nabla d|^2 h\varphi\,dx \\
			&= \int |\nabla d|^2 h\varphi\,dx.
		\end{aligned}
		\]

		For fixed $t\in(a,b]$ choose a smooth $g\ge0$ with $\int g\dx=1$
		and solve, in the reversed time variable $\sigma$,
		\[
		\partial_\sigma q=\Delta q+\Div(u(t-\sigma)q),\qquad
		q(0)=g,\qquad 0\le\sigma\le t-a .
		\]
		The parabolic maximum principle applies after multiplication by
		$\exp(-\int_0^\sigma\|\Div u(t-r)\|_\infty\dd r)$. Thus $q\ge0$ and
		\[
		\frac{\dd}{\dd\sigma}\int q\dx=0,\qquad \|q(\sigma)\|_1=1 .
		\]
		Then 
		interpolation followed by \eqref{eq:gn-tor} yields
		\begin{align*}
			\|q\|_2^3
			&\le\|q\|_1\|q\|_4^2
			\le C\|q\|_2 \|\nabla q\|_2.
		\end{align*}
		On the other hand,
		\begin{align*}
			\frac{\dd}{\dd\sigma}\|q\|_2^2+2\|\nabla q\|_2^2
			&=2\int q\Div(u(t-\sigma)q)\dx
			=-\int u(t-\sigma)\cdot\nabla(q^2)\dx\\
			&=\int(\Div u)(t-\sigma)q^2\dx\\
			&\le C\|\nabla u(t-\sigma)\|_2\|q\|_2
			(\|\nabla q\|_2+L^{-1}\|q\|_2)\\
			&\le \|\nabla q\|_2^2+
			C\big(\|\nabla u(t-\sigma)\|_2^2+L^{-2}\big)\|q\|_2^2 .
		\end{align*}
		Define the integrating factor by
		$\Phi(\sigma)=C\int_0^\sigma(\|\nabla u(t-r)\|_2^2)\dd r$.
		The last two estimates give
		\begin{align*}
			(e^{-\Phi}\|q\|_2^2)' \le -c e^{-\Phi}\|q\|_2^4, \quad
			\frac{\dd}{\dd\sigma}\left(\frac{e^\Phi}{\|q\|_2^2}\right)
			\ge c e^\Phi\ge c.
		\end{align*}
		That means 
		\[
		\frac{e^{\Phi(\sigma)}}{\|q(\sigma)\|_2^2}
		\ge\frac{1}{\|g\|_2^2}+c\sigma 
		\]
		Using $0\le\Phi(\sigma)\le C\delta$ from \eqref{geo:small}, we conclude
		\begin{equation}\label{eq:adjoint}
			\|q(\sigma)\|_2
			\le\frac{e^{\Phi(\sigma)/2}}{\sqrt{\|g\|_2^{-2}+c\sigma}}
			\le C e^{C\delta}\sigma^{-1/2},\qquad 0<\sigma\le t-a .
		\end{equation}
		
		For $a<s<t$,
		\[
		\partial_s q(t-s)=-\Delta q(t-s)-\Div(u(s)q(t-s)).
		\]
		Differentiating the pairing and integrating by parts twice, we obtain
		\begin{align*}
			\frac{\dd}{\dd s}\int(d(s)\cdot e)q(t-s)\dx
			&=\int\big(\partial_s(d\cdot e)-\Delta(d\cdot e)
			+u\cdot\nabla(d\cdot e)\big)q(t-s)\dx\\
			&=\int|\nabla d(s)|^2(d(s)\cdot e)\,q(t-s)\dx .
		\end{align*}
		Since $q(t-s)\ge0$ and $\int q(t-a)\dx=1$, integration yields
		\begin{align*}
			-\int(d(t)\cdot e)g\dx
			&\le m(a)+\sup_{a\le r\le b}m(r)
			\int_a^t\|\nabla d(s)\|_4^2\|q(t-s)\|_2\dd s\\
			&\le m(a)+Ce^{C\delta}\sqrt\delta\,\sup_{a\le r\le b}m(r)
			\int_a^t\frac{\dd s}{\sqrt{(s-a)(t-s)}} .
		\end{align*}
		In the last line we used \eqref{eq:Vpoint} and \eqref{eq:adjoint}.
		Changing variables $s=a+(t-a)\sin^2\theta$ shows that
		\[
		\int_a^t\frac{\dd s}{\sqrt{(s-a)(t-s)}}=
		2\int_0^{\pi/2}\dd\theta=\pi .
		\]
		The arbitrariness of non-negative  smooth $g$  gives
		\[
		\sup_{a\le t\le b}m(t)
		\le m(a)+C\pi e^{C\delta}\sqrt\delta\,\sup_{a\le t\le b}m(t).
		\]
		Choose $\delta$ once and for all so that $C\pi e^{C\delta}\sqrt\delta
		\le 1/2$. We have proved
		\begin{equation}\label{geo:doubling}
			\sup_{a\le t\le b}m(t)\le2m(a),
		\end{equation}
		whenever \eqref{geo:small} holds. Then we could close the continuity argument.
		Starting at $t_0=0$, choose $t_{j+1}$ as the first time when the
		integral in \eqref{geo:small} from $t_j$ equals $\delta$, or take
		$t_{j+1}=T'$ if the remaining integral is smaller. If $t_N=T'$, then
		\[
		(N-1)\delta\le\int_0^{T'}(\|\nabla u\|_2^2+
		\|\nabla d\|_4^4)\dt\le  C(\frac{E}{\mu}+E^2).
		\]
		Iteration of \eqref{geo:doubling} gives
		\begin{align*}
			\sup_{0\le r\le T'}m(r)
			&\le2^Nm(0)
			\le2^{1+1/\delta}
			\exp\left(\frac{C\log 2}{\delta}(\frac{E}{\mu}+E^2)\right)m(0)\\
			&\le C_1 e^{C_2(\frac{E}{\mu}+E^2)}m(0).
		\end{align*}
		Choose $C_*\ge C_2$ and $0<c_*\le(8C_1)^{-1}$ in \eqref{angle}.
		Then $m(0)\le 2\varepsilon_*$ yields
		\[
		\sup_{0\le r\le T'}m(r)
		\le2C_1 c_*e^{-(C_*-C_2)(\frac{E}{\mu}+E^2)}\le\frac14.
		\]
		If $m$ reached $1/2$ for the first time at $T'\le T$, this estimate
		would contradict $m(T')=1/2$. Hence $T'=T$ is admissible and this  yields \eqref{eq:geo}.
	\end{proof}
	
	We now claim that the range of such initial director field can extend beyond a hemisphere. In other words, we need to rule out the existence of another direction \(e'\) such that the entire director field remains contained in the closed hemisphere centered at \(e'\).
	\subsection{Initial images larger than every hemisphere}
	
	Let $K_0$ be the closed convex hull of $d_0(\R^2)$. For a continuous
	representative and any $e\in\mathbb S^2$ we have
	\[
	\|(d_0\cdot e)_-\|_\infty
	=\max\left\{0,\sup_x(-e)\cdot d_0(x)\right\}
	=\max\left\{0,\sup_{y\in K_0}(-e)\cdot y\right\}.
	\]
	Since $K_0$ lies in the closed unit ball, its support function
	$v\mapsto\sup_{y\in K_0}v\cdot y$ is $1$-Lipschitz. Therefore
	\begin{equation}\label{geo:support}
		\xi(d_0):=\min_{e\in\mathbb S^2}\|(d_0\cdot e)_-\|_\infty
		=\max\left\{0,\min_{|v|=1}\sup_{y\in K_0}v\cdot y\right\}.
	\end{equation}
	Clearly, if \(\xi(d_0)>0\), then the initial director field \(d_0(x)\) cannot be contained in any hemisphere.
	For $r>0$, the separating hyperplane theorem gives
	\[
	\overline B_r(0)\subset K_0
	\ \Longleftrightarrow\
	\sup_{|y|\le r}v\cdot y\le\sup_{y\in K_0}v\cdot y
	\ \text{for all }|v|=1
	\ \Longleftrightarrow\
	r\le\min_{|v|=1}\sup_{y\in K_0}v\cdot y .
	\]
	Here $B_r(0)\subset\R^3$. Thus $\xi(d_0)$ is the radius of the largest ball
	centered at the origin and contained in $K_0$, with value zero if $0\notin\operatorname{int}K_0$.
	The geometric hypothesis in Theorem~\ref{thm:main} is exactly
	$\xi(d_0)\le\varepsilon_*$. A closed hemisphere contains the initial
	image if and only if $\xi(d_0)=0$.
	
	We construct a family with $\xi(d_0)>0$. Fix $0\le\chi\le1$ in
	$C_c^\infty((1,2))$ with $\max\chi=1$. Write
	$y=(2x_1,x_2)=(r\cos\theta,r\sin\theta)$,
	$\phi(r)=(\pi/2+\alpha)\chi(r)$, where $0<\alpha\le\pi/6$.
	For integers $N\ge1$ let
	\begin{equation}\label{eq:fullcap}
		d_0(x)=\big(\sin\phi(r)\cos(2N\theta),\
		\sin\phi(r)\sin(2N\theta),\ \cos\phi(r)\big).
	\end{equation}
	The map is constant near the origin and outside the elliptic annulus.
	As $r$ varies, $\phi$ covers $[0,\pi/2+\alpha]$ and $2N\theta$
	covers the full longitude. Taking the convex hull of each
	horizontal circle fills in the corresponding disk. Hence
	\[
	d_0(\R^2)=\{y\in\mathbb S^2:y_3\ge-\sin\alpha\},\qquad
	K_0=\overline \|\sqrt\rho\,\dot u\|_2(0)\cap\{y_3\ge-\sin\alpha\},\qquad
	\xi(d_0)=\sin\alpha .
	\]
	Moreover,
	\begin{align*}
		|\partial_r d_0|^2&=|\phi'(r)|^2,\qquad
		|\partial_\theta d_0|^2=4N^2\sin^2\phi(r),\\
		\|\nabla_x d_0\|_2^2
		&=\frac12\int_{\R^2}
		(4|\partial_{y_1}d_0|^2+|\partial_{y_2}d_0|^2)\dd y\\
		&\sim  \int_1^2\left(|\phi'(r)|^2+
		\frac{4N^2}{r^2}\sin^2\phi(r)\right)r\dd r .
	\end{align*}
	On a fixed subinterval where $\chi\ge1/2$ we have
	$\pi/4\le\phi\le2\pi/3$ and $\sin^2\phi\ge1/2$. Thus
	$cN^2\le\|\nabla d_0\|_2^2\le C(1+N^2)$ uniformly in $\alpha$.
	Keep the fluid data fixed and take $E_N=C(1+N^2)\ge E$ independently
	of $\alpha$. Choosing
	\[
	0<\sin\alpha\le\min\{\frac12,c_*\exp[-C_*(E_N/\mu+E_N^2)]\}
	\]
	gives \eqref{angle} for arbitrarily large director energy.
	The shift $\theta\mapsto\theta+\pi$ leaves \eqref{eq:fullcap} invariant.
	These nonradial data are therefore compatible with even initial
	density and odd velocity. A rotation of the target allows any
	prescribed far-field director.

	\section{Integrability Estimates}\label{sec:local}

	
In this section, we firstly derive some $L^p$-integrability estimates of $\nabla d$, $\rho$ and $\rho u$ for $p\geq 2$ with constants independent of $\|\rho\|_{L^\infty}$. 
	
	\subsection{$L^p$-integrability estimates for the gradient of director}
	
	\begin{lemma}\label{lem:director-lower}
		For each fixed $2\le p<\infty$,
		\begin{align}
			&\sup_{t\le T}\|\nabla d\|_p^p
			+\int_0^T\!\!\int 
			(1+|\nabla d|^2+|\nabla d|^{p-2})|\nabla^2d|^2\dx\dt
			\le C_{p,T},\label{director-p}\\
			&\sup_{t\le T}\|\wt^\frac{a}{2}\,\nabla d\|_2^2
			+\int_0^T\|\wt^\frac{a}{2}\,\nabla^2d\|_2^2\dt
			\le C_T.\label{director-w}
		\end{align}
	\end{lemma}
	
	\begin{proof}
		Differentiating the third equation of \eqref{system}, we obtain, for
		$i=1,2$,
		\begin{equation}\label{eq:Fdiff}
			(D_t-\Delta)\partial_i d
			=(\partial_i|\nabla d|^2)d+|\nabla d|^2\partial_i d
			-\sum_{j=1}^2\partial_i u_j\,\partial_j d .
		\end{equation}
		Take the inner product with $|\nabla d|^{p-2}\partial_i d$, sum over
		$i$, and use $d\cdot\partial_i d=\frac12\partial_i|d|^2=0$.
		The material derivative and the diffusion term satisfy
		\begin{align*}
			&\sum_i\int |\nabla d|^{p-2}\partial_i d\cdot D_t\partial_i d\dx
			=\frac1p\frac{\dd}{\dd t}\|\nabla d\|_p^p
			-\frac1p\int\Div u\,|\nabla d|^p\dx,\\
			&-\sum_i\int|\nabla d|^{p-2}\partial_i d\cdot\Delta\partial_i d\dx\\
			&\qquad=\int |\nabla d|^{p-2}|\nabla^2d|^2\dx
			+(p-2)\sum_j\int|\nabla d|^{p-4}
			\left(\sum_i\partial_i d\cdot\partial_{ij}d\right)^2\dx .
		\end{align*}
		The last term is zero for $p=2$. For $p>2$ its integrand extends by
		zero on $\{\nabla d=0\}$ since the square is bounded by
		$|\nabla d|^2|\nabla^2d|^2$. Therefore
		\begin{align*}
			\frac1p\frac{\dd}{\dd t}\|\nabla d\|_p^p
			&+\int|\nabla d|^{p-2}|\nabla^2d|^2\dx\\
			&\le \frac1p\int\Div u\,|\nabla d|^p\dx
			+\int|\nabla d|^{p+2}\dx\\
			&\quad-\sum_{i,j}\int |\nabla d|^{p-2}
			\partial_i u_j\,(\partial_i d\cdot\partial_j d)\dx\\
			&\le C\big(\|\nabla u\|_2+\|\nabla d\|_4^2\big)
			\big\||\nabla d|^{p/2}\big\|_4^2 .
		\end{align*}
		Since $|\nabla|\nabla d||\le|\nabla^2d|$ almost everywhere,
		\begin{align*}
			\big\|\nabla(|\nabla d|^{p/2})\big\|_2^2
			&\le \frac{p^2}{4}\int|\nabla d|^{p-2}|\nabla^2d|^2\dx,\\
			\big\||\nabla d|^{p/2}\big\|_4^2
			&\le C_p\|\nabla d\|_p^{p/2}
			\left(\int|\nabla d|^{p-2}|\nabla^2d|^2\dx\right)^{1/2}.
		\end{align*}
		Here the second line follows from \eqref{app:large}. Applying
		the Young inequality to the resulting product we gives
		\begin{equation}\label{dir:p-diff}
			\begin{aligned}
				&\frac{\dd}{\dd t}\|\nabla d\|_p^p
				+\frac p2\int|\nabla d|^{p-2}|\nabla^2d|^2\dx\\
				&\qquad\le C_p\big(\|\nabla u\|_2^2+\|\nabla d\|_4^4 \big)
				\|\nabla d\|_p^p .
			\end{aligned}
		\end{equation}
		The initial bounds and \eqref{app:large} give
		\[
		\|\nabla d_{0}\|_p^p
		\le C_p\|\nabla d_{0,L}\|_2^2\|\nabla^2d_{0,L}\|_2^{p-2}\le C_p
		\quad (p>2).
		\]
		By \eqref{eq:geo}, Gronwall's inequality applied to \eqref{dir:p-diff}
		implies
		\[
		\sup_{t\le T}\|\nabla d\|_p^p \leq C_p\exp\{C_p(1+\frac{E_0}{\mu}+E_0^2)\}
		\]
		Integrating \eqref{dir:p-diff}
		for the chosen $p$ and for $p=2,4$ gives \eqref{director-p}.
		
		We next multiply \eqref{eq:Fdiff} by $\wt^a\partial_i d$ and sum over $i$.
		Integrating by parts,
		we obtain
		\begin{align*}
			&\frac12\frac{\dd}{\dd t}\|\wt^\frac{a}{2}\,\nabla d\|_2^2+
			\|\wt^\frac{a}{2}\,\nabla^2d\|_2^2\\
			&\quad=-\sum_{i,j}\int\partial_j\wt^a\,
			\partial_i d\cdot\partial_{ij}d\dx
			+\frac12\int \wt^a\Div u\,|\nabla d|^2\dx\\
			&\qquad+\frac12\int (u\cdot\nabla \wt^a)|\nabla d|^2\dx
			+\int \wt^a|\nabla d|^4\dx
			-\sum_{i,j}\int \wt^a\partial_i u_j\,
			(\partial_i d\cdot\partial_j d)\dx .
		\end{align*}
		The derivative of the weight satisfies
		$|\nabla \wt^a|\le C\wt^a\wt^{-1/2}\le C\wt^a$ by \eqref{eq:weights}. Thus
		\begin{align*}
			\int |\nabla w||\nabla d||\nabla^2d|\dx
			&\le \frac14\|\sqrt w\,\nabla^2d\|_2^2+C\|\sqrt w\,\nabla d\|_2^2,\\
			\int w\big(|\nabla u|+|\nabla d|^2\big)|\nabla d|^2\dx
			&\le \big(\|\nabla u\|_2+\|\nabla d\|_4^2\big)
			\|\sqrt w\,\nabla d\|_4^2 .
		\end{align*}
		For the remaining term, by \eqref{weighted-v} and
		\eqref{eq:basic}, we derive 
		\begin{align*}
			\int |u||\nabla w||\nabla d|^2\dx
			&\le C\|ur^{-1/2}\|_8\|\sqrt w\,\nabla d\|_{16/7}^2\\
			&\le C_T(1+\|\nabla u\|_2)
			\|\sqrt w\,\nabla d\|_2^{3/2}\|\sqrt w\,\nabla d\|_4^{1/2}\\
			&\le C_T(1+\|\nabla u\|_2)
			\big(\|\sqrt w\,\nabla d\|_2^2+\|\sqrt w\,\nabla d\|_4^2\big).
		\end{align*}
		In view of $\nabla\sqrt w=\frac12\sqrt w\,\nabla\log w$,
		\eqref{app:large} implies
		\begin{align*}
			\|\sqrt w\,\nabla d\|_4^2
			&\le C\|\sqrt w\,\nabla d\|_2
			\|\nabla(\sqrt w\,\nabla d)\|_2 \\
			&\le C\|\sqrt w\,\nabla d\|_2
			\big(\|\sqrt w\,\nabla^2d\|_2+\|\sqrt w\,\nabla d\|_2\big).
		\end{align*}
		Substituting the last estimates and absorbing another
		$\frac14\|\sqrt w\,\nabla^2d\|_2^2$ by Young's inequality yields
		\[
		\frac{\dd}{\dd t}\|\sqrt w\,\nabla d\|_2^2+\|\sqrt w\,\nabla^2d\|_2^2
		\le C_T(1+\|\nabla u\|_2^2+\|\nabla d\|_4^4)\|\sqrt w\,\nabla d\|_2^2 .
		\]
		The initial weighted bound, \eqref{eq:geo} and Gronwall's inequality
		give \eqref{director-w}.
	\end{proof}
	
	\subsection{$L^r$-integrability of the density}

	We now define the effective viscous flux, vorticity and two potentials by
	\begin{equation}
		G=(2\mu+\lambda)\Div u-P, \quad
		\omega=\nabla^\perp\cdot u,
	\end{equation}
	and
	\begin{equation}
		\Theta(\rho)=2\mu\log\rho+\frac{\rho^\beta}{\beta},
		\psi=(-\Delta)^{-1}\Div(\rho u).
	\end{equation}
	
	Obviously, the Hardy--Littlewood--Sobolev inequality gives
	\[
	\|\psi\|_4\le C\|\rho u\|_{4/3}.
	\]
	And by \eqref{regularity}, \eqref{weighted-v} , H\"older's inequality, we have 
	\[
	\begin{aligned}
		\|\rho u\|_{4/3}&\le\|\sqrt\rho\|_4\|\sqrt\rho u\|_2,\qquad
		\|\nabla\psi\|_4\le C\|\rho u\|_4,\\
		\|\rho u\otimes u\|_2
		&\le\|\rho r^{1/2}\|_{8/3}\|u r^{-1/4}\|_{16}^2 .
	\end{aligned}
	\]
	
	Obviously,
	\[
	D_t\Theta(\rho)=\left(\frac{2\mu}{\rho}+\rho^{\beta-1}\right)
	(-\rho\Div u)=-(2\mu+\lambda)\Div u=-G-P .
	\]
	The divergence of the momentum equation is
	\begin{align*}
		\partial_t\Div(\rho u)&+\Div\Div(\rho u\otimes u)
		==\Delta G-\Div\Div S.
	\end{align*}
	Hence, we obtain 
	\begin{align*}
		\partial_t\psi=-G -\sum_{i,j}R_iR_j(\rho u_i u_j)
		-\sum_{i,j}R_iR_jS_{ij},\quad  u\cdot\nabla\psi=\sum_{i,j}u_iR_iR_j(\rho u_j).
	\end{align*}
	Denote that 
	\[
	\mathcal C=\sum_{i,j}[u_i,R_iR_j](\rho u_j),\qquad
	\mathcal S=-\sum_{i,j}R_iR_jS_{ij}.
	\]
	Adding these two equalities and subtracting the sum from the equation
	for $\Theta(\rho)$, we arrive at
	\begin{equation}\label{trans}
		\begin{aligned}
			D_t(\Theta(\rho)-\psi)+P =-\mathcal C-\mathcal S.
		\end{aligned}
	\end{equation}
	We will use the equation \eqref{trans} to derive the $L^r$-integrability of the density for any fixed $r\geq 1$. 
	
	\begin{lemma}\label{lem:moments}
		Let $\beta>1$. For every fixed $1\le r<\infty$ and $2\le p<\infty$,
		we have
		\begin{equation}\label{rho-p}
			\sup_{0\le t\le T}\|\rho(t)\|_r \le C_{r,T}
		\end{equation}
		and 
		\begin{equation}\label{eq:rho-v-fixed}
			\|\rho u\|_p \le C_{p,T}(\|\sqrt\rho\,u\|_2+\|\nabla u\|_2).
		\end{equation}
	\end{lemma}
	
	\begin{proof}
		Fix an integer $m\ge2$ sufficiently large, and put
		\[
		n=m\beta+1,\qquad p=\frac n\beta=\frac{mn}{n-1},\qquad
		f=(\Theta(\rho)-\psi)_+,\qquad
		Y(t)=\int  \rho f^m\dx .
		\]
		The continuity equation  give
		\begin{align*}
			\partial_t(\rho f^m)+\Div(\rho u f^m)
			&=m\rho f^{m-1}D_t(\Theta(\rho)-\psi),
		\end{align*}
		which, integrating on $\mathbb{R}^2$, implies that
		\begin{equation}
						Y'+m\int\rho P f^{m-1}\dx
			=-m\int\rho f^{m-1}(\mathcal C+\mathcal S)\dx .
		\end{equation}
		Using H\"older's inequality twice and yields
		\begin{align*}
			\int\rho f^{m-1}|g|\dx
			&\le Y^{1-1/m}\left(\int\rho |g|^m\dx\right)^{1/m},\\
			\left(\int\rho |g|^m\dx\right)^{1/m}
			&\le \|\rho\|_n^{1/m}\|g\|_{mn/(n-1)} .
		\end{align*}
		Dropping the nonnegative pressure term $\rho P\ge0$, we obtain
		\begin{equation}\label{eq:Y-moment}
			\begin{aligned}
			Y'&\le m Y^{1-1/m}\left(\int\rho|\mathcal C|^m+\rho|\mathcal{S}|^m\dx\right)^\frac{1}{m}\\
			&\le C_mY^{1-1/m}
			\left(
			\|\rho\|_n^{1/m}(\|\mathcal C\|_{mn/(n-1)}+\|\mathcal S\|_{mn/(n-1)})\right)\\
			&\leq C_{m,T}Y^{1-1/m}\|\rho\|_n^{1/m}(\|\nabla u\|_2\|\rho u\|_p+1),
			\end{aligned}
		\end{equation}
		where we have used the following estimates
		\begin{equation}\label{eq:comm-rho}
			\|\mathcal C\|_p\le C_p\|\nabla u\|_2\|\rho u\|_p,\qquad
			\|\mathcal S\|_p\le C_p\|\nabla d\|_{2p}^2\le C_{p,T}.
		\end{equation}
		getting from \eqref{eq:comm0} and \eqref{director-p} that, for $p=mn/(n-1)>1$. 
		
		To estimate $\|\rho u\|_p$, we distribute the factors
		of \eqref{eq:factor} according to
		\[
		\frac{\beta}{n}=\frac1p
		=\sigma+\frac{a\sigma}{4}+\frac{1-\sigma}{n}
		=\frac1n+\sigma\left(1+\frac a4-\frac1n\right).
		\]
		Thus, $\sigma=4(\beta-1)/((4+a)n-4)>0$. This is where the strict
		inequality $\beta>1$ enters. For large $m$, $0<\sigma<1$ and
		$4/(a\sigma)\ge2$. \eqref{weighted-v} implies
		\begin{align*}
			\|\rho u\|_p
			&\le\|\rho \wt^a\|_1^\sigma\|u \wt^{-a\sigma}\|_{4/(a\sigma)}
			\|\rho\|_n^{1-\sigma}\\
			&\le C_{m,T}(\|\sqrt\rho\,u\|_2+\|\nabla u\|_2)\|\rho\|_n^{1-\sigma}\\
			&\le C_{m,T}(1+\|\nabla u\|_2)(1+\|\rho\|_n).
		\end{align*}
		Plugging this estimate into \eqref{eq:Y-moment} leads to
		\begin{equation}\label{eq:Y-moment-1}
			\begin{aligned}
			Y'
			&\le C_{m,T}Y^{1-1/m}\|\rho\|_n^{1/m}
			(1+\|\nabla u\|_2^2)(1+\|\rho\|_n)\\
			&\le C_{m,T}Y^{1-1/m}(1+\|\nabla u\|_2^2)(1+\|\rho\|_n^{1+1/m}).
		\end{aligned}
		\end{equation}
		
		Now we recover the density moment from $Y$.
		Since 
		\[
		\frac{1}{2n}=\frac{n+1}{2n}-\frac12,\qquad
		\frac{n+1}{2n}=\frac12+\frac{1}{2n},
		\]
		the Hardy–Littlewood–Sobolev and Hölder inequalities give 
		\begin{align*}
			\|\psi\|_{2n}
			&\le C_n\|\nabla\psi\|_{2n/(n+1)}
			\le C_n\|\rho u\|_{2n/(n+1)}\\
			&\le C_n\|\sqrt\rho\,u\|_2\|\sqrt\rho\|_{2n}
			\le C_n\|\rho\|_n^{1/2}.
		\end{align*}
		For $s=2n/(2n-m)$, we have
		$1/s=1-\theta+\theta/n$ with $\theta=m/(2(n-1))=1/(2\beta)$.
		It follows that
		\begin{align*}
			\int\rho|\psi|^m\dx
			&\le\|\rho\|_s\|\psi\|_{2n}^m
			\le C_m\|\rho\|_1^{1-\theta}\|\rho\|_n^{\theta+m/2}
			\le C_m\|\rho\|_n^{n/(2\beta)} .
		\end{align*}
		On $\{\rho<1\}$ we have $\rho^n\le\rho$, whereas on $\{\rho\ge1\}$,
		\[
		\frac{\rho^\beta}{\beta}\le\Theta(\rho)
		=(\Theta(\rho)-\psi)+\psi\le f+|\psi|.
		\]
		In view of $n-1=m\beta$ and $1/(2\beta)<1$, Young's inequality yields
		\begin{align*}
			\|\rho\|_n^n
			&\le\|\rho\|_1+\beta^m\int_{\{\rho\ge1\}}\rho(f+|\psi|)^m\dx\\
			&\le C_m(1+Y)+C_m\big(\|\rho\|_n^n\big)^{1/(2\beta)}
			\le C_m(1+Y)+\frac12\|\rho\|_n^n .
		\end{align*}
		Consequently,
		\begin{equation}\label{moment:recover}
			\|\rho\|_n^n\le C_m(1+Y).
		\end{equation}
		At $t=0$, the positive part satisfies
		$\Theta(\rho_{0})_+\le C\rho_{0}^\beta$. Hence
		\begin{align*}
			Y(0)&\le C_m\left(\int\rho_{0}^{1+m\beta}\dx+
			\int\rho_{0}|\psi(0)|^m\dx\right)\\
			&\le C_m\left(\|\rho_{0}\|_n^n+
			\|\rho_{0}\|_n^{n/(2\beta)}\right)\le C_m,
		\end{align*}
		using $\|\rho_{0}\|_n^n\le\|\rho_{0}\|_\infty^{n-1}\|\rho_{0}\|_1$.
		
		Since the fact 
		\[
		1+\frac1m\le\beta+\frac1m=\frac{n}{m}.
		\]
		Thus \eqref{moment:recover} gives
		\[
		Y^{1-1/m}(1+\|\rho\|_n^{\beta/2}+\|\rho\|_n^{1+1/m})
		\le C_mY^{1-1/m}(1+Y)^{1/m}\le C_m(1+Y).
		\]
		Combining this with \eqref{eq:Y-moment} and  yields
		\[
		\frac{Y'}{1+Y}
		\le C_{m,T}\big(1+\|\nabla u\|_2^2+\|\sqrt\lambda\,\Div u\|_2^2\big).
		\]
		Integrating in time and using \eqref{eq:basic}, we find
		\[
		\log\frac{1+Y(t)}{1+Y(0)}
		\le C_{m,T}\big(T+2E/\mu+2E\big),\qquad
		\sup_{t\le T}\|\rho(t)\|_n^n\le C_{m,T}.
		\]
		
		For any fixed $1\le r<\infty$, choose $m$ so that $n>r$ and interpolate
		between $L^1$ and $L^n$ to obtain \eqref{rho-p}.
		
		Finally, for arbitrary $p\ge2$ finite, take $n=2p$ and
		$\sigma=(1/p-1/n)/(1+a/4-1/n)$. Then $0<\sigma<1$,
		$4/(a\sigma)\ge2$ and $1/p=\sigma+a\sigma/4+(1-\sigma)/n$.
		Using \eqref{eq:factor}, \eqref{weighted-v} and \eqref{rho-p},
		we obtain
		\[
		\|\rho u\|_p
		\le\|\rho \wt^a\|_1^\sigma\|u\wt^{-a\sigma}\|_{4/(a\sigma)}
		\|\rho\|_{2p}^{1-\sigma}
		\le C_{p,T}(\|\sqrt\rho\,u\|_2+\|\nabla u\|_2).
		\]
		This proves \eqref{eq:rho-v-fixed}.
	\end{proof}

	\section{An estimate for the logarithm of the dissipation}\label{sec:energy}
	
	Fix a regular time $s_0>0$ in the initial interval supplied by
	Lemma~\ref{lem:local}. We work on $I=[s_0,T]$ in this section and
	Section~\ref{sec:upper}. The upper endpoint may vary below a
	prescribed finite time as long as the solution exists. Constants
	may depend on that time, $s_0$ and the bounds on the initial local
	interval. They are independent of
	\[
	R=1+\sup_{0\le t\le T}\|\rho(t)\|_\infty
	\]
	and require no positive lower bound for $\rho$. We keep $R$ fixed
	when differentiating in time. For $2\le p<\infty$,
	\eqref{rho-p} and \eqref{director-p} give
	\begin{equation}\label{en-fixed}
		\sup_{t\in I}
		\big(\|P\|_p+\|\lambda\|_p+\|\nabla d\|_p\big)
		=\sup_{t\in I}\big(\|\rho\|_{\gamma p}^{\gamma}
		+\|\rho\|_{\beta p}^{\beta}+\|\nabla d\|_p\big)\le C_p .
	\end{equation}

	\subsection{Estimates of the pressure-corrected effective velocity}
	In this subsection, we introduce a pressure-corrected effective velocity, which is new and very
	important in the analysis below. This new velocity is closely related to the effective viscous
	flux $G$, and the Helmholtz decomposition of velocity $u$, but fundamentally different from, the
	Bresch-Desjardins (BD) effective velocity introduced in \cite{Bresc.D2006a}.
	
	Let $g(\rho)$ denote the viscosity-normalized pressure as follows
	\begin{equation}\label{pc}
		g(\rho)=\frac{P}{2\mu+\lambda}.
	\end{equation}
	Define the pressure-induced dilatational velocity $z$ by
	\begin{equation}
		w=\nabla\Delta^{-1}g
	\end{equation}
	Taking the divergence, vorticity, and Laplacian of $w$, one has
\begin{equation}
		\Div w=g,\quad \nabla^\perp\cdot w=0,\quad \Delta w=\nabla g,
\end{equation}
which implies that
\begin{equation}
	\mu\Delta w+\nabla((\mu+\lambda)\Div w)
	=\nabla\big((2\mu+\lambda)g\big)=\nabla P.
\end{equation}
	Next, define the pressure-corrected effective velocity $v$ by
	\begin{equation}
		v=u-w
	\end{equation}
	Then, $v$ satisfies that
	\begin{equation}\label{div-curl-v}
		\operatorname{div} v=\operatorname{div} u-g(\rho)=\frac{G}{2\mu+\lambda},\qquad \nabla^\perp\cdot v=\nabla^\perp\cdot u=\omega.
	\end{equation}
	Since
	\[
	\nabla\Div u+\nabla^\perp\omega =\Delta u,
	\]
	then, the original momentum $\eqref{system}_2$ equation can be written as
	\begin{equation}\label{pressure-split}
			\rho\dot u=\nabla((2\mu+\lambda)\Div u-P)+\mu\nabla^\perp\omega-\Div S =\nabla G+\mu\nabla^\perp\omega-\Div S,
	\end{equation}
	and
	\begin{equation}\label{eqn-v}
					\rho \dot v=\nabla((2\mu+\lambda)\Div v)+\mu\nabla^\perp\omega-\Div S-\rho \dot w=\nabla G+\mu\nabla^\perp\omega-\Div S-\rho \dot w .
	\end{equation}
	The follow lemma gives the basic energy estimates of the pressure-corrected effective velocity.
	\begin{lemma}\label{lem:potential}
		For any fixed $2<p<\infty$, we have
		\begin{equation}\label{w-est-1}
				\|w\|_\infty+\|\nabla w\|_2+\|\nabla w\|_p\le C_p,
		\end{equation}
		\begin{equation}\label{w-est-2}
							\|\dot w\|_p+\|\sqrt\rho \dot w\|_2+\|\rho \dot w\|_4
			\le C_p\|\nabla u\|_2 
		\end{equation}
		and
		\begin{equation}\label{v-entropy}
			\sup_{0\le t\le T}\int\rho|v|^2\,dx+\int_{0}^{T}\int\left(\mu|\nabla v|^2+(\mu+\lambda(\rho))(\operatorname{div} v)^2\right)\,dx\,dt\leq C.
		\end{equation}
	\end{lemma}
	
	\begin{proof}
		Using $\dot \rho=-\rho\Div u$ in \eqref{pc}, we obtain
		\begin{equation}\label{eq of g}
			\partial_tg+\Div(gu)=(g-\rho g')\Div u.
		\end{equation}
		Since $\rho g'=g(\gamma-\beta\lambda/(2\mu+\lambda))$ so that $|g-\rho g'|\leq C_{\beta,\gamma}g$. Then,
		\eqref{rho-p} leads to
		\[
		\|(g-\rho g')\|_r+\|g\|_r\le C\|\rho\|_{\gamma r}^{\gamma}\le C_r,
		\qquad 1\le r<\infty .
		\]
		Thus, the Calder\'on--Zygmund inequality gives $$\|\nabla w\|_r\le C_r\|g\|_r\leq C_r,\quad1<r<\infty$$
		For any $t\in[0,T]$, $x\in\mathbb{R}^2$ since
		$$w(t,x)=\frac{1}{2\pi}\int\ln|x-y|\nabla_yg(t, y)dy,$$
		we have
		$$|w(t,x)|\leq C\int\frac{g(t, y)}{|x-y|}dy.$$
		Then, for $r>2$, one has
		\begin{equation}
			\begin{aligned}
				|z(t,x)|&\leq C\int_{|x-y|\leq 1}\frac{g(t,y)}{|x-y|}dy+C\int_{|x-y|>1}\frac{g(t,y)}{|x-y|}dy\\
				&\leq C\|g\|_r+C\|g\|_1\leq C_r.
			\end{aligned}
		\end{equation}
		
		Applying $\nabla\Delta^{-1}$ on \eqref{eq of g} yields that
		\begin{equation}\label{pc-mat}
			\begin{aligned}
				\dot w=\nabla\Delta^{-1}\left((g-\rho g')\Div u\right)
				+\sum_{i=1}^2\big[u_i,\nabla\Delta^{-1}\partial_i]g.
			\end{aligned}
		\end{equation}
		H\"older's inequality and  \eqref{app:large} gives that, for $p>2$
		\[
		\|\nabla\Delta^{-1}((g-\rho g')\Div u)\|_p
		\le C_p\|(g-\rho g')\Div u\|_{2p/(p+2)}\le C_p\|g\|_p\|\Div u\|_2
		\le C_p\|\nabla u\|_2.
		\]
		It follows from \eqref{eq:comm0} that
		\[
		\sum_{i=1}^2\|[u_i,\nabla\Delta^{-1}\partial_i]g\|_p
		\le\|u\|_{\text{BMO}}\|g\|_p\le C_p\|\nabla u\|_2\|g\|_p\le C_p\|\nabla u\|_2.
		\]
		Substitution into \eqref{pc-mat} yields the $L^p,p>2$ bound for $\dot w$.
		Consequently, we get
		\[
		\|\sqrt\rho \dot w\|_2+\|\rho \dot w\|_4
		\le \|\rho\|_2^{1/2}\|\dot w\|_4+\|\rho\|_8\|\dot w\|_8
		\le C\|\nabla u\|_2.
		\]
		Finally, through multiplying \eqref{eqn-v} by $v$ and integrating by parts, we have
		\begin{equation}\label{rho-v-L2}
			\begin{aligned}		&\frac12\frac{d}{dt}\int\rho|v|^2\,dx+\int\left(\mu|\nabla^\perp\cdot v|^2+(2\mu+\lambda(\rho))(\operatorname{div} v)^2\right)\,dx
				\\
				&\qquad=-\int\rho\,\dot{w}\cdot v\,dx+\int S:\nabla v\,dx\\
				&
				\le \|\sqrt{\rho}\dot{h}\|_{2}\|\sqrt{\rho}v\|_{2}+\|\nabla d\|_4^2\|\nabla v\|_2.
			\end{aligned}
		\end{equation}
		which yields that
		$$\frac{d}{dt}\|\sqrt{\rho}v\|_{L^2}\leq \|\sqrt{\rho}\dot{h}\|_{L^2}.$$
		For any $t\leq T$, integrating the above inequality from $0$ to $t$ gives that
		\begin{equation}
			\begin{aligned}
				\|\sqrt{\rho}v\|_{L^2}&\leq \|\sqrt{\rho_0}v_0\|_{L^2}+\int_{0}^{t}\|\sqrt{\rho}\dot{h}\|_{L^2}\,dt\\
				&\leq\|\sqrt{\rho_0}u_0\|_{L^2}+\|\rho_0\|_{L^1}^\frac{1}{2}\|h_0\|_{\infty}+C_T\left(\int_{0}^{T}\|\sqrt{\rho}\dot{h}\|_{L^2}^2\,dt\right)^\frac{1}{2}\leq C_T.
			\end{aligned}
		\end{equation}
		Furthermore, integrating \eqref{rho-v-L2}  from $0$ to $T$ leads to 
		\begin{equation}
			\int_{0}^{T}\int\left(\mu|\nabla v|^2+(\mu+\lambda(\rho))(\operatorname{div} v)^2\right)\,dx\,dt\leq C_T.
		\end{equation}  
	\end{proof}

	\subsection{The modified energy and a weighted flux inequality}
	For a constant $C_0$ to be chosen, set
	\begin{equation}\label{def-H}
		H(t)=C_0+\int\left(\mu\omega^2+\frac{G^2}{2\mu+\lambda}
		+|\nabla^2d|^2-2S:\nabla u\right)\dx .
	\end{equation}
	It follows from \eqref{div-curl-v} that
	\begin{equation}\label{quadratic}
		\begin{aligned}
			&\int\big(\mu|\nabla v|^2+(\mu+\lambda)(\Div v)^2\big)\dx =\int\left(\mu\omega^2+\frac{G^2}{2\mu+\lambda}\right)\dx .
		\end{aligned}
	\end{equation}
	Next, by $\Div u=(G+P)/(2\mu+\lambda)$ and \eqref{en-fixed},
	\begin{align*}
		\|\nabla u\|_2^2
		&=\|\omega\|_2^2+\|\Div u\|_2^2\\
		&\le\|\omega\|_2^2+\frac1\mu\int\frac{G^2}{2\mu+\lambda}\dx
		+\frac{1}{2\mu^2}\|P\|_2^2\\
		&\le C\left(1+\int\left(\mu\omega^2+
		\frac{G^2}{2\mu+\lambda}\right)\dx\right).
	\end{align*}
	Since $\|S\|_2\le C\|\nabla d\|_4^2\le C$, Young's inequality gives
	\begin{align*}
		2\left|\int S:\nabla u\dx\right|
		&\le\epsilon\|\nabla u\|_2^2+\epsilon^{-1}\|S\|_2^2\\
		&\le \frac12\int\left(\mu\omega^2+\frac{G^2}{2\mu+\lambda}\right)\dx
		+C
	\end{align*}
	upon fixing $\epsilon$ small enough. We may thus choose $C_0$
	independent of $R $ such that $H\ge1$ and
	\begin{equation}\label{H-coercive}
		\begin{aligned}
			H& \geq C\left( 1+\|\omega\|_2^2+
			\int\frac{G^2}{2\mu+\lambda}\dx+\|\nabla^2d\|_2^2\right) \\
			&\ge C(1+\|\nabla u\|_2^2+\|\nabla^2d\|_2^2) .
		\end{aligned}
	\end{equation}
	The reverse estimate needed in the time integral follows from
	\[
	\frac{G^2}{2\mu+\lambda}
	\le 2(2\mu+\lambda)(\Div u)^2+\frac{1}{\mu}P^2 .
	\]
	Indeed, using the uniform bounds on the approximate data and then
	\eqref{eq:basic}, \eqref{director-p} and \eqref{en-fixed}, we get
	\begin{align*}
		H(0)&\le C\big(1+(1+\|\rho_0\|_\infty^\beta)\|\nabla u_0\|_2^2
		+\|\rho_0\|_{2\gamma}^{2\gamma}+\|\nabla^2d_0\|_2^2\big)
		\le C,\\
		\int_0^T H\dt
		&\le C\int_0^T \big(1+\|\nabla u\|_2^2+\|\sqrt\lambda\Div u\|_2^2
		+\|P\|_2^2+\|\nabla^2d\|_2^2\big)\dt\le C .
	\end{align*}
	Thus,
	\begin{equation}\label{H-base}
		\begin{aligned}
			H(t)&\ge1,\qquad
			1+\|\nabla u\|_2+\|\nabla^2d\|_2\le C\sqrt H,\\
			H(0)&+\int_0^T\left(H+\big\||\nabla d|\,|\nabla^2d|\big\|_2^2\right)\dt
			\le C .
		\end{aligned}
	\end{equation}
	In \eqref{pressure-split}, the two terms $\nabla G$ and
	$\nabla^\perp\omega$ are orthogonal in $L^2$, since
	$\Div\nabla^\perp\omega=0$. Hence
	\begin{align*}
		\|\nabla G\|_2^2+\mu^2\|\nabla\omega\|_2^2
		&=\|\rho\dot u+\Div S\|_2^2\\
		&\le 2\|\rho\|_\infty\|\sqrt\rho\,\dot u\|_2^2
		+2\int|\nabla d|^2|\Delta d|^2\dx .
	\end{align*}
	Because of  $2\mu+\lambda\le C R^\beta$. This and \eqref{H-coercive} imply
	\begin{equation}\label{G-two}
		\begin{aligned}
			\|\nabla G\|_2+\|\nabla\omega\|_2
			&\le C\left(\sqrt R \|\sqrt\rho\,\dot u\|_2+\big\||\nabla d|\,|\nabla^2d|\big\|_2\right),\\
			\|G\|_2&\le \|2\mu+\lambda\|_\infty^{1/2}
			\left(\int\frac{G^2}{2\mu+\lambda}\dx\right)^{1/2}
			\le C R^{\beta/2}\sqrt H .
		\end{aligned}
	\end{equation}
	
	\begin{lemma}\label{lem:weighted}
		For $2\le s<\infty$ we have
		\begin{equation}\label{flux-s}
			\begin{aligned}
				\|G\|_s+\|\omega\|_s+\|\nabla u\|_s \le C_s R^{\beta/s}H^{1/s}
				\left(\sqrt H+\sqrt R \|\sqrt\rho\,\dot u\|_2+\big\||\nabla d|\,|\nabla^2d|\big\|_2
				\right)^{1-2/s}.
			\end{aligned}
		\end{equation}
		Moreover, for effective viscous flux \(G\), we have 
		\begin{equation}\label{G-weighted}
			\begin{aligned}
				&\left\|\frac{G^2}{2\mu+\lambda}\right\|_2
				+\|\omega\|_4^2+\|\nabla u\|_4^2\\
				&\quad\le C\sqrt{\log(\e+R)}\,\sqrt H
				\left(\sqrt H+\sqrt R \|\sqrt\rho\,\dot u\|_2+\big\||\nabla d|\,|\nabla^2d|\big\|_2\right).
			\end{aligned}
		\end{equation}
	\end{lemma}
	
	\begin{proof}
		The estimates \eqref{app:large}, \eqref{G-two} and \eqref{H-coercive}
		give
		\begin{align*}
			\|G\|_s+\|\omega\|_s
			&\le C\sqrt{s}\big(\|G\|_2+\|\omega\|_2\big)^{2/s}
			\big(\|\nabla G\|_2+\|\nabla\omega\|_2\big)^{1-2/s}\\
			&\le C_s R^{\beta/s}H^{1/s}
			\left(\sqrt H+\sqrt R \|\sqrt\rho\,\dot u\|_2+\big\||\nabla d|\,|\nabla^2d|\big\|_2
			\right)^{1-2/s}.
		\end{align*}
		By \eqref{app:cz} and \eqref{en-fixed}, we have 
		\[
		\|\nabla u\|_s\le C_s(\|\Div u\|_s+\|\omega\|_s)
		\le C_s(\|G\|_s+\|P\|_s+\|\omega\|_s), 
		\]
		then we get \eqref{flux-s} .
		
		Considering  \eqref{H-coercive}, we obtain that
		\[
		\left\|\frac{G}{\sqrt{2\mu+\lambda}} \right\|_2\le C\sqrt H.
		\]
		For $0<\delta\le1/2$, take $s=2(1+\delta)/\delta$. Then 
		H\"older's inequality and \eqref{app:large} show that
		\begin{align*}
			\left\|\frac{G^2}{2\mu+\lambda}\right\|_2
			&\le C\left\|\frac{G}{\sqrt{2\mu+\lambda}}\right\|_2^{1-\delta}
			\|G\|_s^{1+\delta}\\
			&\le C H^{(1-\delta)/2}s^{(1+\delta)/2}
			\|G\|_2^{2(1+\delta)/s}\|\nabla G\|_2^{(1-2/s)(1+\delta)}\\
			&\le C \delta^{-1/2} H^{(1-\delta)/2}
			(R^{\beta/2}\sqrt H)^\delta\|\nabla G\|_2 .
		\end{align*}
		where we used  that $2(1+\delta)/s=\delta$, $(1-2/s)(1+\delta)=1$ and
		\[
		s^{(1+\delta)/2}\le
		3^{(1+\delta)/2}\delta^{-1/2}\exp(-\delta\log\delta/2)
		\le C\delta^{-1/2}.
		\]
		We now choose
		\[
		\delta=\frac1{2\log(\e+R)},\qquad
		R^{\beta\delta/2}
		=\exp\!\left(\frac{\beta\log R}{4\log(\e+R)}\right)\le \e^{\beta/4}.
		\]
		Therefore
		\[
		\left\|\frac{G^2}{2\mu+\lambda}\right\|_2
		\le C\sqrt{\log(\e+R)}\,\sqrt H\|\nabla G\|_2 .
		\]
		Finally, by \eqref{app:large} and $2\mu+\lambda\ge2\mu$,
		\begin{align*}
			\|\omega\|_4^2&\le C\|\omega\|_2\|\nabla\omega\|_2
			\le C\sqrt H\|\nabla\omega\|_2,\\
			\|\Div u\|_4^2
			&=\left\|\frac{(G+P)^2}{(2\mu+\lambda)^2}\right\|_2
			\le C\left\|\frac{G^2}{2\mu+\lambda}\right\|_2+C\|P\|_4^2,\\
			\|\nabla u\|_4^2&\le C(\|\Div u\|_4^2+\|\omega\|_4^2).
		\end{align*}
		Together with \eqref{G-two} these bounds give \eqref{G-weighted}.
	\end{proof}

	\begin{proposition}\label{prop:log}
		The functional $H$ defined in \eqref{def-H} satisfies
		\begin{align}
			&\sup_{0\le t\le T}\log H(t)+
			\int_0^T\left(\frac{\|\sqrt\rho\dot u\|_2^2+\|\nabla^3d\|_2^2}{H}
			+\left|\frac{\dd}{\dd t}\log H\right|\right)\dt
			\le C R\log(\e+R),\label{log-H}\\
			&\int_0^T\left(\frac{\|\nabla u\|_4^2}{\sqrt H}
			+\sqrt{\log(\e+R)}\,\|\nabla G\|_2+\sqrt R \|\sqrt\rho\,\dot u\|_2\right)\dt
			\le C R\log(\e+R).\label{norm-H}
		\end{align}
	\end{proposition}
	
	\begin{proof}
		First, using \(\eqref{system}_1\) we have  
		\begin{align*}
			\Div\dot u
			&=D_t\Div u+\partial_i u_j\,\partial_j u_i\\
			&=D_t\Div u+(\partial_1u_1)^2+(\partial_2u_2)^2
			+2\partial_1u_2\,\partial_2u_1\\
			&=D_t\Div u+(\Div u)^2-2\det\nabla u,\\
			\nabla^\perp\cdot\dot u
			&=D_t\omega+\partial_2u_i\,\partial_i u_1-
			\partial_1u_i\,\partial_i u_2\\
			&=D_t\omega+(\partial_2u_1-\partial_1u_2)
			(\partial_1u_1+\partial_2u_2)
			=D_t\omega+\omega\Div u .
		\end{align*}
		Testing \eqref{pressure-split} by $2\dot u$
		and integrating by parts gives
		\begin{equation}\label{en-test}
			2\|\sqrt\rho\,\dot u\|_2^2=-2\int G\Div\dot u\dx
			-2\mu\int\omega\,\nabla^\perp\cdot\dot u\dx
			+2\int S:\nabla\dot u\dx .
		\end{equation}
		For the vorticity term,
		\begin{align*}
			-2\mu\int\omega\,\nabla^\perp\cdot\dot u\dx
			&=-\mu\int D_t(\omega^2)\dx-2\mu\int\omega^2\Div u\dx\\
			&=-\mu\frac{\dd}{\dd t}\|\omega\|_2^2-\mu\int\omega^2\Div u\dx .
		\end{align*}
		For the flux term, use \( \eqref{system}_1 \) to compute
		\[
		D_tG=(2\mu+\lambda)D_t\Div u-\beta\lambda(\Div u)^2
		+\gamma P\Div u,
		\]
		and 
		\[
		D_t\left(\frac{G^2}{2\mu+\lambda}\right)=\frac{2G}{2\mu+\lambda}D_tG+
		\frac{\beta\lambda G^2}{(2\mu+\lambda)^2}\Div u .
		\]
		Substitution of these two equalities yields
		\begin{align*}
			-2\int G\Div\dot u\dx
			&=-2\int\frac{G}{2\mu+\lambda}D_tG\dx
			+2\gamma\int\frac{PG}{2\mu+\lambda}\Div u\dx\\
			&\quad -2\int\left(1+\frac{\beta\lambda}{2\mu+\lambda}\right)
			G(\Div u)^2\dx+4\int G\det\nabla u\dx ,
		\end{align*}
		and
		\begin{align*}
			-2\int\frac{G}{2\mu+\lambda}D_tG\dx
			=-\frac{\dd}{\dd t}\int\frac{G^2}{2\mu+\lambda}\dx+\int\left(1+\frac{\beta\lambda}{2\mu+\lambda}\right) \frac{G^2}{2\mu+\lambda}\Div u\dx .
		\end{align*}
		Because of 
		\[
		G(\Div u)^2=\frac{G^2+PG}{2\mu+\lambda}\Div u
		\]
		and collecting the coefficients of $G^2$ and $PG$, we obtain from
		\eqref{en-test}
		\begin{equation}\label{deriv-H}
			\begin{aligned}
				&\frac{\dd}{\dd t}\int\left(\mu\omega^2+\frac{G^2}{2\mu+\lambda}\right)\dx
				+2\|\sqrt\rho\,\dot u\|_2^2=2\int S:\nabla\dot u\dx+\mathcal I,\\
				\mathcal I
				&=4\int G\det\nabla u\dx-\mu\int\omega^2\Div u\dx\\
				&\quad-\int\left(1+\frac{\beta\lambda}{2\mu+\lambda}\right)
				\frac{G^2}{2\mu+\lambda}\Div u\dx\\
				&\quad+2\int\left(\gamma-1-\frac{\beta\lambda}{2\mu+\lambda}\right)
				\frac{PG}{2\mu+\lambda}\Div u\dx .
			\end{aligned}
		\end{equation}
		
		By the Jacobian estimate \eqref{eq:jacobian} and the Poincar\'e
		inequality on balls,
		\begin{align*}
			\left|\int G\det\nabla u\dx\right|
			&\le C[G]_{\mathrm{BMO}}\|\nabla u_1\|_2\|\nabla u_2\|_2\\
			&\le C\|\nabla G\|_2\|\nabla u\|_2^2 .
		\end{align*}
		The remaining coefficients in parentheses in \eqref{deriv-H} are
		bounded by $C(\beta,\gamma)$. Since
		\[
		\frac{2|PG|}{2\mu+\lambda}\le
		\frac{G^2}{2\mu+\lambda}+\frac{P^2}{2\mu},
		\]
		we deduce from \eqref{en-fixed}, \eqref{H-base} and
		\eqref{G-weighted} that
		\begin{equation}\label{fluid-err}
			\begin{aligned}
				|\mathcal I|
				&\le C\|\nabla G\|_2\|\nabla u\|_2^2\\
				&\quad+C\|\nabla u\|_2\left(\|\omega\|_4^2+
				\left\|\frac{G^2}{2\mu+\lambda}\right\|_2+\|P\|_4^2\right)\\
				&\le C\sqrt{\log(\e+R)}\,\|\nabla u\|_2\sqrt H
				\left(\sqrt H+\sqrt R \|\sqrt\rho\,\dot u\|_2+\big\||\nabla d|\,|\nabla^2d|\big\|_2\right).
			\end{aligned}
		\end{equation}
		Here the first term in the upper bound uses only
		$\|\nabla G\|_2$ from \eqref{G-two}. 
		
		From $\partial_j\dot u_i=D_t\partial_j u_i+
		\partial_j u_m\,\partial_m u_i$, we obtain
		\begin{equation}\label{cross}
			\begin{aligned}
				2\int S:\nabla\dot u\dx
				&=2\int D_t(S:\nabla u)\dx-2\int D_tS:\nabla u\dx+2\int S:(\nabla u)^2\dx\\
				&=2\frac{\dd}{\dd t}\int S:\nabla u\dx
				-2\int(D_tS+S\Div u):\nabla u\dx+2\int S:(\nabla u)^2\dx .
			\end{aligned}
		\end{equation}
		To compute $D_tS$,
		we differentiate the equation for $d$ to get
		\begin{equation}\label{en-director}
			D_t\partial_i d=\partial_i\Delta d+
			(\partial_i|\nabla d|^2)d+|\nabla d|^2\partial_i d
			-\partial_i u_m\,\partial_m d .
		\end{equation}
		Since $d\cdot\partial_i d=0$, we obtain that 
		\begin{align*}
			D_t(\partial_i d\cdot\partial_j d)
			&=\partial_i\Delta d\cdot\partial_j d+
			\partial_j\Delta d\cdot\partial_i d\\
			&\quad+2|\nabla d|^2\partial_i d\cdot\partial_j d\\
			&\quad-\partial_i u_m\,\partial_m d\cdot\partial_j d
			-\partial_j u_m\,\partial_m d\cdot\partial_i d .
		\end{align*}
		Taking its trace gives
		\[
		\frac12 D_t|\nabla d|^2
		=\partial_i\Delta d\cdot\partial_i d+|\nabla d|^4
		-\partial_i u_m\,\partial_m d\cdot\partial_i d .
		\]
		Combining these formulas in $D_tS_{ij}$ yields
		\[
		|D_tS|\le C\big(|\nabla d|\,|\nabla^3d|+|\nabla d|^4
		+|\nabla u|\,|\nabla d|^2\big).
		\]
		We have, for any $\eta>0$,
		\begin{align*}
			C\int |\nabla d|\,|\nabla^3d|\,|\nabla u|\dx
			&\le \eta \|\nabla^3d\|_2^2+C_\eta\int|\nabla d|^2|\nabla u|^2\dx,\\
			\int |\nabla d|^4|\nabla u|\dx
			&\le \|\nabla d\|_8^4\|\nabla u\|_2\le C(1+\|\nabla u\|_2^2),\\
			\int |\nabla d|^2|\nabla u|^2\dx
			&\le \|\nabla d\|_4^2\|\nabla u\|_4^2\le C\|\nabla u\|_4^2 ,
		\end{align*}
		where we used \eqref{en-fixed}. Since $|S|\le C|\nabla d|^2$,
		\eqref{cross} now gives
		\begin{equation}\label{elastic-err}
			\begin{aligned}
				&\left|2\int S:\nabla\dot u\dx
				-2\frac{\dd}{\dd t}\int S:\nabla u\dx\right|\\
				&\quad\le 2\int |D_t S|\,|\nabla u|\dx
				+C\int|\nabla d|^2|\nabla u|^2\dx\\
				&\quad\le \eta \|\nabla^3d\|_2^2+C_\eta\|\nabla u\|_4^2+C(1+\|\nabla u\|_2^2).
			\end{aligned}
		\end{equation}
		
		Multiplying \eqref{en-director} by $-\Delta\partial_i d$, summing in $i$
		and integrating by parts, we have 
		\begin{align*}
			\frac12\frac{\dd}{\dd t}\|\nabla^2d\|_2^2+\|\nabla^3d\|_2^2
			&=\int u_m\partial_m\partial_i d\cdot\Delta\partial_i d\dx+\int\partial_i u_m\,\partial_m d\cdot\Delta\partial_i d\dx\\
			&\quad-\int\partial_i(|\nabla d|^2d)\cdot\Delta\partial_i d\dx .
		\end{align*}
		For the first integral, integration by parts in $x_j$ gives
		\begin{align*}
			\int u_m\partial_m\partial_i d\cdot\Delta\partial_i d\dx
			&=-\int\partial_j u_m\,\partial_m\partial_i d\cdot
			\partial_j\partial_i d\dx-\frac12\int u_m\partial_m|\nabla^2d|^2\dx\\
			&=-\int\partial_j u_m\,\partial_m\partial_i d\cdot
			\partial_j\partial_i d\dx+\frac12\int\Div u\,|\nabla^2d|^2\dx .
		\end{align*}
		Each component of $\nabla^2d$ has zero mean. By \eqref{app:large}
		and the Young inequality,
		\begin{align*}
			\left|\int u_m\partial_m\partial_i d\cdot\Delta\partial_i d\dx\right|
			&\le C\|\nabla u\|_2\|\nabla^2d\|_4^2\\
			&\le C\|\nabla u\|_2\|\nabla^2d\|_2 \|\nabla^3d\|_2\\
			&\le \frac16 \|\nabla^3d\|_2^2+C\|\nabla u\|_2^2\|\nabla^2d\|_2^2.
		\end{align*}
		For the remaining terms, use
		$|\nabla(|\nabla d|^2d)|\le 2|\nabla d|\,|\nabla^2d|+|\nabla d|^3$
		to find
		\begin{align*}
			\left|\int\partial_i u_m\,\partial_m d\cdot\Delta\partial_i d\dx\right|
			&\le \frac16 \|\nabla^3d\|_2^2+C\int|\nabla u|^2|\nabla d|^2\dx\\
			&\le \frac16 \|\nabla^3d\|_2^2+C\|\nabla u\|_4^2,\\
			\left|\int\partial_i(|\nabla d|^2d)\cdot\Delta\partial_i d\dx\right|
			&\le \left(2\big\||\nabla d|\,|\nabla^2d|\big\|_2+
			\|\nabla d\|_6^3\right)\|\nabla^3d\|_2\\
			&\le \frac16 \|\nabla^3d\|_2^2+C\big\||\nabla d|\,|\nabla^2d|\big\|_2^2+C .
		\end{align*}
		Multiplying by two after absorption yields
		\begin{equation}\label{F-higher}
			\begin{aligned}
				\frac{\dd}{\dd t}\|\nabla^2d\|_2^2+\|\nabla^3d\|_2^2
				\le C(1+\|\nabla u\|_2^2\|\nabla^2d\|_2^2)+C\big\||\nabla d|\,|\nabla^2d|\big\|_2^2+C\|\nabla u\|_4^2 .
			\end{aligned}
		\end{equation}
		
		Take $\eta=1/2$ in \eqref{elastic-err} and add \eqref{F-higher}
		to \eqref{deriv-H}. By \eqref{H-base}, \eqref{fluid-err} and
		\eqref{G-weighted},
		\begin{align*}
			&H'+2\|\sqrt\rho\,\dot u\|_2^2+\frac12 \|\nabla^3d\|_2^2\\
			&\quad\le C(1+\|\nabla u\|_2^2)H
			+C\big\||\nabla d|\,|\nabla^2d|\big\|_2^2
			+C\|\nabla u\|_4^2+|\mathcal I|\\
			&\quad\le C(1+\|\nabla u\|_2^2)H+C\big\||\nabla d|\,|\nabla^2d|\big\|_2^2\\
			&\qquad+C\sqrt{\log(\e+R)}(1+\|\nabla u\|_2)\sqrt H
			\left(\sqrt H+\sqrt R \|\sqrt\rho\,\dot u\|_2+\big\||\nabla d|\,|\nabla^2d|\big\|_2\right).
		\end{align*}
		To exhibit the power of $R$, split the last product at $\sqrt R \|\sqrt\rho\,\dot u\|_2$.
		By Young's inequality and $R,H\ge1$,
		\begin{align*}
			&C\sqrt{R\log(\e+R)}(1+\|\nabla u\|_2)\sqrt H \|\sqrt\rho\,\dot u\|_2\\
			&\qquad\le \|\sqrt\rho\,\dot u\|_2^2+CR\log(\e+R)(1+\|\nabla u\|_2^2)H,\\
			&C\sqrt{\log(\e+R)}(1+\|\nabla u\|_2)\sqrt H
			\left(\sqrt H+\big\||\nabla d|\,|\nabla^2d|\big\|_2\right)\\
			&\qquad\le C\log(\e+R)(1+\|\nabla u\|_2^2)H
			+C\big\||\nabla d|\,|\nabla^2d|\big\|_2^2 .
		\end{align*}
		Dividing by $H$ gives
		\begin{equation}\label{H-diff}
			\begin{aligned}
				\frac{\dd}{\dd t}\log H+\frac{\|\sqrt\rho\,\dot u\|_2^2+\|\nabla^3d\|_2^2}{2H}
				&\le C R\log(\e+R)(1+\|\nabla u\|_2^2)+C\big\||\nabla d|\,|\nabla^2d|\big\|_2^2 .
			\end{aligned}
		\end{equation}
		Integration and \eqref{H-base} imply, for $0\le t\le T$,
		\[
		\log H(t)+\frac12\int_0^t\frac{\|\sqrt\rho\,\dot u\|_2^2+\|\nabla^3d\|_2^2}{H}\dd s
		\le \log H(0)+C R\log(\e+R)\le C R\log(\e+R).
		\]
		The right hand side of \eqref{H-diff} is nonnegative, so it
		also bounds the positive part of $(\log H)'$. Using
		$|a|=2a_+-a$ and $H(T)\ge1$ gives
		\begin{align*}
			\int_0^T|(\log H)'|\dt
			&=2\int_0^T\big((\log H)'\big)_+\dt+\log H(0)-\log H(T)\le C R\log(\e+R).
		\end{align*}
		This proves \eqref{log-H}.
		
		Finally, by \eqref{H-base} and \eqref{log-H},
		\begin{align*}
			&\int_0^T\sqrt R \|\sqrt\rho\,\dot u\|_2\dt
			\le\sqrt R\left(\int_0^T H\dt\right)^{1/2}
			\left(\int_0^T\frac{\|\sqrt\rho\,\dot u\|_2^2}{H}\dt\right)^{1/2}
			\le CR\sqrt{\log(\e+R)},\\
			&\int_0^T\left(\sqrt H+\big\||\nabla d|\,|\nabla^2d|\big\|_2\right)\dt\le (2T)^{1/2}\left(\int_0^T
			\left(H+\big\||\nabla d|\,|\nabla^2d|\big\|_2^2\right)\dt\right)^{1/2}
			\le C.
		\end{align*}
		Substituting in \eqref{G-two} and \eqref{G-weighted}, we obtain
		\begin{align*}
			&\int_0^T\left(\frac{\|\nabla u\|_4^2}{\sqrt H}
			+\sqrt{\log(\e+R)}\,\|\nabla G\|_2\right)\dt\\
			&\quad\le C\sqrt{\log(\e+R)}\big(1+R\sqrt{\log(\e+R)}\big)
			\le C R\log(\e+R).
		\end{align*}
		This proves \eqref{norm-H}.
	\end{proof}

	\section{The upper bound of the density}\label{sec:upper}
	
	Let $I=[s_0,T]$, where $s_0 \geq  0$.
	For a particle path $X'=u(X,t)$ carrying positive density, we
	shall use the identity
	\begin{equation}\label{linear-form}
		\begin{aligned}
			&\Theta(\rho(X(t_2),t_2))-\Theta(\rho(X(t_1),t_1))\\
			&\qquad +\int_{t_1}^{t_2}P(X(t),t)\dt
			=-\int_{t_1}^{t_2}G(X(t),t)\dt,
		\end{aligned}
	\end{equation}
	for $s_0\le t_1\le t_2\le T$. We estimate the signed integral of $G$
	by testing the momentum equation against a kernel centered at $X(t)$.
	\begin{proposition}\label{prop:rho}
		For each prescribed finite $T$,
		\begin{equation}\label{density-bound}
			\sup_{0\le t\le T}\|\rho(t)\|_\infty\le C_T .
		\end{equation}
	\end{proposition}
	
	\subsection{Averages of the effective viscous flux}
	Choose a nonincreasing $\eta\in C^\infty([0,\infty))$ with
	$\eta=1$ on $[0,1/2]$ and $\eta=0$ on $[1,\infty)$. For $\ell>0$
	and $y\in\R^2\setminus\{0\}$ let
	\begin{equation}\label{kernel}
		K_\ell(y)=\eta(|y|/\ell)\frac{y}{2\pi|y|^2},\qquad
		a_\ell(y)=-\frac{\eta'(|y|/\ell)}{2\pi\ell|y|}.
	\end{equation}
	Thus $\operatorname{supp} a_\ell\subset
	\{\ell/2\le|y|\le\ell\}$. We claim that, in distributions,
	\begin{equation}\label{ker-div}
		\Div K_\ell=\delta_0-a_\ell,\quad
		\nabla^\perp\cdot K_\ell=0,\quad
		a_\ell\ge0,\quad \int_{\R^2}a_\ell\dx=1 .
	\end{equation}
	In fact, writing $\nu(\theta)=(\cos\theta,\sin\theta)$, for every
	$\varphi\in C_c^\infty(\R^2)$, set \(y = s \nu(\theta) \) we have
	\begin{align*}
		-\int K_\ell\cdot\nabla\varphi\dx
		&=-\frac{1}{2\pi}\int_0^{2\pi}\int_0^\ell
		\eta(s/\ell)\partial_s\varphi(s\nu(\theta))\dd s\dd\theta\\
		&=\varphi(0)+\frac{1}{2\pi\ell}\int_0^{2\pi}\int_0^\ell
		\eta'(s/\ell)\varphi(s\nu(\theta))\dd s\dd\theta\\
		&=\varphi(0)-\int a_\ell\varphi\dx .
	\end{align*}
	Choosing $\varphi=1$ on a neighborhood of $\overline{B_\ell(0)}$
	gives 
	\[
	\int_{\R^2}a_\ell\dx=1 .
	\] 
	The similiar caculation leads to, 
	\[
	\int K_\ell\cdot\nabla^\perp\varphi\dx
	=\frac1{2\pi}\int_0^\ell\frac{\eta(s/\ell)}s
	\left(\int_0^{2\pi}\partial_\theta\varphi(s\nu(\theta))\dd\theta
	\right)\dd s=0 .
	\]
	Here $\nabla^\perp=(\partial_2,-\partial_1)$. Define
	\[
	A_\ell f(x)=\int_{\R^2}a_\ell(y-x)f(y)\dd y .
	\]
	The substitution $y=\ell\xi$ gives
	\begin{equation}\label{ann-scale}
		a_\ell(y)=\ell^{-2}a_1(y/\ell),\qquad
		\|a_\ell\|_2^2=\ell^{-2}\int_{|\xi|\le1}|a_1(\xi)|^2\dd\xi .
	\end{equation}
	
	\begin{lemma}\label{lem:ann}
		Let $f\in H^1(\R^2)$ and $0<\ell\le h<\infty$. Then
		\begin{equation}\label{mean-diff}
			|A_\ell f(x)-A_h f(x)|
			\le C\sqrt{1+\log(h/\ell)}\,\|\nabla f\|_2 .
		\end{equation}
		In particular, for the absolutely continuous radius
		\begin{equation}\label{scale}
			\ell(t)=\frac{1}{R\sqrt{H(t)}},\qquad
			\frac{\ell'(t)}{\ell(t)}=-\frac12(\log H(t))',
		\end{equation}
		where $H$ is given by \eqref{def-H}, we have
		\begin{equation}\label{avg-bound}
			\int_{s_0}^T\|A_{\ell(t)}G(t)\|_\infty\dt
			\le C_T R\log(\e+R).
		\end{equation}
	\end{lemma}
	
	\begin{proof}
		By \eqref{ker-div} the two point masses cancel. Consequently
		\begin{align*}
			A_\ell f(x)-A_h f(x)
			&=\int \Div_y(K_h-K_\ell)(y-x) f(y)\dd y\\
			&=-\int (K_h-K_\ell)(y-x)\cdot\nabla f(y)\dd y .
		\end{align*}
		Clearly that \(\text{sppt} \{K_h-K_\ell\} \subset [\frac{\ell}{2}, h] \). Hence
		\[
		\|K_h-K_\ell\|_2^2
		\le\frac{1}{2\pi}\int_{\ell/2}^h\frac{\dd s}s
		=\frac{1}{2\pi}\log(2h/\ell).
		\]
		Cauchy's inequality gives \eqref{mean-diff}.
		
		As $R$ is fixed on the chosen interval and $H\ge1$, we obtain
		from \eqref{scale} and \eqref{log-H}
		\begin{equation}\label{scale-cost}
			\begin{aligned}
				&0<\ell\le1,\qquad R\ell\sqrt H=1,\\
				&\int_{s_0}^T\frac{|\ell'|}{\ell}\dt
				=\frac12\int_{s_0}^T|(\log H)'|\dt\le C_T R\log(\e+R).
			\end{aligned}
		\end{equation}
		At each fixed time choose the comparison radius
		\[
		h=\frac{R^{\beta/2}}{\sqrt H},\qquad
		\frac h\ell=R^{1+\beta/2}\ge1,\qquad
		1+\log(h/\ell)\le C_\beta\log(\e+R).
		\]
		Due to  \eqref{ann-scale}, we have that
		\[
		|A_hG(x)|\le \|a_h\|_2\|G\|_2
		\le C\frac{\sqrt H}{R^{\beta/2}}R^{\beta/2}\sqrt H=CH .
		\]
		Combining this with \eqref{mean-diff}, we obtain
		\[
		\|A_\ell G\|_\infty
		\le C H+C\sqrt{\log(\e+R)}\,\|\nabla G\|_2 .
		\]
		Integrating in time and using \eqref{H-base} and \eqref{norm-H},
		we obtain \eqref{avg-bound}.
	\end{proof}
	
	\subsection{A local velocity average in a region of small mass}
	
	Choose $\phi\in C_c^\infty(\|\nabla^3d\|_2(0))$ with $0\le\phi\le1$ and
	$\phi=1$ on $\|\sqrt\rho\,\dot u\|_2(0)$. Set $\chi=\phi^4$ and
	\begin{equation}\label{average-v}
		\begin{aligned}
			\chi_X(y,t)&=\chi\left(\frac{y-X(t)}{\ell(t)}\right),\qquad
			m(t)=\int\rho(y,t)\chi_X(y,t)\dd y,\\
			c_X(t)&=\frac1{m(t)}\int\rho(y,t)\chi_X(y,t)v(y,t)\dd y .
		\end{aligned}
	\end{equation}
	We have $0<m\le4\pi R\ell^2$ for every positive-density approximation.
	We will use no uniform lower bound on $m$. Define
	\begin{equation}\label{def-pot}
		\begin{aligned}
			M_X(t)&=\int K_{\ell(t)}(y-X(t))\rho(y,t)\dd y,\\
			\Pi_X(t)&=\int K_{\ell(t)}(y-X(t))\cdot
			\rho(y,t)(v(y,t)-c_X(t))\dd y .
		\end{aligned}
	\end{equation}
	In $\partial_\ell K_\ell$ the spatial argument is kept fixed.
	
	\begin{lemma}\label{lem:center}
		Uniformly in the trajectory we have
		\begin{gather}
			|M_X|\le C\sqrt{Rm},\label{mass-k}\\
			|\Pi_X|+\int|\ell\partial_\ell K_\ell(y-X)|\rho|v-c_X|\dd y
			\le C R\ell\|\nabla v\|_2\le C,\label{pot-bd}\\
			\begin{aligned}
				|c_X'\cdot M_X|
				&\le C\sqrt R\big(\|\sqrt\rho\,\dot u\|_2+\|\nabla u\|_2\big)\\
				&\quad+C R\ell\|\nabla u\|_4\|\nabla v\|_4
				+C\frac{|\ell'|}{\ell}.
			\end{aligned}\label{center-bd}
		\end{gather}
	\end{lemma}
	
	\begin{proof}
		Since $\chi_X=1$ on $B_\ell(X)$, for every $s>0$,
		\begin{align*}
			&2\pi|M_X|\le \int_{B_\ell(X)}\frac{\rho(y)}{|y-X|}\dd y\le R\int_{|\xi|\le s}\frac{\dd\xi}{|\xi|}
			+\frac1s\int_{B_\ell(X)\setminus B_s(X)}\rho(y)\dd y
			\le 2\pi Rs+\frac ms.
		\end{align*}
		Taking $s=\sqrt{\frac{m}{R}}$ proves \eqref{mass-k}.
		
		Let $v_{B_{2\ell}(X)}$ be the ordinary spatial average over
		$B_{2\ell}(X)$. Jensen's inequality applied to
		$\rho\chi_X\dd y/m$ gives, for $p=2,4$,
		\[
		m|c_X-v_{B_{2\ell}(X)}|^p
		\le \int\rho\chi_X |v-v_{B_{2\ell}(X)}|^p\dd y .
		\]
		Using the Sobolev--Poincar\'e inequality on this ball we get
		\begin{equation}\label{variance}
			\begin{aligned}
				\int\rho\chi_X|v-c_X|^p\dd y
				&\le 2^{p-1}\int\rho\chi_X|v-v_{B_{2\ell}(X)}|^p\dd y\\
				&\quad+2^{p-1}m|c_X-v_{B_{2\ell}(X)}|^p\\
				&\le 2^p R\int_{B_{2\ell}(X)} |v-v_{B_{2\ell}(X)}|^p\dd y\\
				&\le C R\ell^2\|\nabla v\|_{L^2(B_{2\ell}(X))}^p .
			\end{aligned}
		\end{equation}
		Direct differentiation gives
		\[
		\ell\partial_\ell K_\ell(\xi)
		=-\frac{|\xi|}{\ell}\eta'(|\xi|/\ell)\frac{\xi}{2\pi|\xi|^2},
		\qquad
		|K_\ell(\xi)|+|\ell\partial_\ell K_\ell(\xi)|
		\le\frac{C}{|\xi|}\mathbf 1_{\{0<|\xi|\le\ell\}} .
		\]
		Moreover,
		\[
		\int_{B_\ell(X)}\frac{\rho}{|y-X|^{4/3}}\dd y
		\le 2\pi R\int_0^\ell s^{-1/3}\dd s=3\pi R\ell^{2/3}.
		\]
		Thus H\"older's inequality with exponents $4$ and $4/3$ yields
		\begin{align*}
			\int_{B_\ell(X)}\frac{\rho|v-c_X|}{|y-X|}\dd y
			&\le \left(\int\rho\chi_X|v-c_X|^4\dd y\right)^{1/4}
			\left(3\pi R\ell^{2/3}\right)^{3/4}\\
			&\le C(R\ell^2)^{1/4}\|\nabla v\|_2
			(R\ell^{2/3})^{3/4}\\
			&=C R\ell\|\nabla v\|_2.
		\end{align*}
		Since $v=u-z$, by \eqref{w-est-1} and \eqref{H-base},
		\[
		R\ell\|\nabla v\|_2
		\le H^{-1/2}(\|\nabla u\|_2+\|\nabla w\|_2)
		\le C H^{-1/2}(1+\|\nabla u\|_2)\le C .
		\]
		This proves \eqref{pot-bd}.
		
		The continuity equation and periodicity imply, componentwise,
		\begin{equation}\label{path-transport}
			\begin{aligned}
				\frac{\dd}{\dd t}\int\rho f\dd y
				&=\int\big(-\Div(\rho u)f+\rho\partial_t f\big)\dd y\\
				&=\int\rho(\partial_t f+u\cdot\nabla f)\dd y .
			\end{aligned}
		\end{equation}
		Applying this formula to $\chi_X$ and $\chi_Xv$ gives
		\[
		m'=\int\rho D_t\chi_X\dd y,\qquad
		(m c_X)'=\int \rho\chi_X D_t v\dd y+\int\rho vD_t\chi_X\dd y .
		\]
		Subtracting $m'c_X$, we find
		\begin{equation}\label{derivative-c}
			m c_X'=\int\rho\chi_X D_t v\dd y+
			\int\rho(v-c_X)D_t\chi_X\dd y .
		\end{equation}
		In particular the last integrand contains $v-c_X$. From
		$\dot v=\dot u-\dot w$ and \eqref{w-est-2},
		\begin{equation}\label{center-acc}
			\begin{aligned}
				\left|\int\rho\chi_XD_t v\dd y\right|
				&\le \left(\int\rho\chi_X\dd y\right)^{1/2}
				\left(\int\rho\chi_X|D_t w|^2\dd y\right)^{1/2}\\
				&\le\sqrt m\big(\|\sqrt\rho\,\dot u\|_2+\|\sqrt\rho D_tw\|_2\big)
				\le\sqrt m\big(\|\sqrt\rho\,\dot u\|_2+C\|\nabla u\|_2\big).
			\end{aligned}
		\end{equation}
		The chain rule and $X'=u(X,t)$ give
		\[
		D_t\chi_X=
		\left(\frac{u(y,t)-u(X,t)}{\ell}
		-\frac{\ell'}{\ell}\frac{y-X}{\ell}\right)
		\cdot\nabla\chi\left(\frac{y-X}{\ell}\right).
		\]
		The choice $\chi=\phi^4$ implies
		\[
		|\nabla\chi|=4\phi^3|\nabla\phi|\le C\chi^{3/4}\le C\chi^{1/2}.
		\]
		For $y\in B_{2\ell}(X)$, Morrey's inequality at exponent $4$ yields
		\begin{equation}\label{osc-v}
			\begin{aligned}
				|u(y)-u(X)|&\le C|y-X|^{1/2}\|\nabla u\|_4,\\
				|v(y)-c_X|
				&\le \frac1m\int_{B_{2\ell}(X)}
				\rho(\xi)\chi_X(\xi)|v(y)-v(\xi)|\dd\xi\\
				&\le \frac{C(4\ell)^{1/2}}m\|\nabla v\|_4
				\int\rho(\xi)\chi_X(\xi)\dd\xi
				\le C\ell^{1/2}\|\nabla v\|_4 .
			\end{aligned}
		\end{equation}
		For the part involving the translation of the ball we thus have
		\begin{align*}
			&\frac1\ell\int_{B_{2\ell}(X)}\rho|v-c_X||u(y)-u(X)|
			\left|\nabla\chi\left(\frac{y-X}\ell\right)\right|\dd y\\
			&\quad\le C\|\nabla u\|_4\|\nabla v\|_4
			\int_{B_{2\ell}(X)}\rho\chi_X^{1/2}\dd y\\
			&\quad\le C\|\nabla u\|_4\|\nabla v\|_4
			\left(\int\rho\chi_X\dd y\right)^{1/2}
			\left(\int_{B_{2\ell}(X)}\rho\dd y\right)^{1/2}\\
			&\quad\le C\sqrt m\sqrt R\,\ell\|\nabla u\|_4\|\nabla v\|_4 .
		\end{align*}
		
		For the dilation of the ball we retain $\chi_X^{3/4}$ and use
		\[
		\rho\chi_X^{3/4}|v-c_X|
		=(\rho\chi_X |v-c_X|^4)^{1/4}
		(\rho\chi_X^{2/3})^{3/4}.
		\]
		H\"older's inequality with exponents $3/2$ and $3$ gives
		\[
		\int_{B_{2\ell}(X)}\rho\chi_X^{2/3}\dd y
		\le \left(\int\rho\chi_X\dd y\right)^{2/3}
		\left(\int_{B_{2\ell}(X)}\rho\dd y\right)^{1/3}
		\le C m^{2/3}(R\ell^2)^{1/3}.
		\]
		Combining this with \eqref{variance}, we obtain
		\begin{equation}\label{dilation}
			\begin{aligned}
				&\int_{B_{2\ell}(X)}\rho\chi_X^{3/4}|v-c_X|\dd y\\
				&\quad\le\left(\int\rho\chi_X|v-c_X|^4\dd y\right)^{1/4}
				\left(\int_{B_{2\ell}(X)}\rho\chi_X^{2/3}\dd y\right)^{3/4}\\
				&\quad\le C (R\ell^2)^{1/4}\|\nabla v\|_2
				m^{1/2}(R\ell^2)^{1/4}
				= C\sqrt m\sqrt R\,\ell\|\nabla v\|_2 .
			\end{aligned}
		\end{equation}
		Since $|y-X|/\ell\le2$ on the support of the cut-off,
		\eqref{derivative-c}--\eqref{dilation} yield
		\begin{align*}
			\sqrt m |c_X'|
			&\le \|\sqrt\rho\,\dot u\|_2+C\|\nabla u\|_2
			+C\sqrt R\,\ell\|\nabla u\|_4\|\nabla v\|_4
			+C\frac{|\ell'|}{\ell}\sqrt R\,\ell\|\nabla v\|_2 .
		\end{align*}
		Multiplying by $|M_X|/\sqrt m\le C\sqrt R$ and using
		$R\ell\|\nabla v\|_2\le C$ gives \eqref{center-bd}.
		In particular all factors $m^{-1/2}$ have canceled.
	\end{proof}
	
	\subsection{Integration along a particle path}
	
	\begin{lemma}\label{lem:path}
		For every trajectory $X$ and $0\le t_1\le t_2\le T$,
		\begin{equation}\label{path-bd}
			\left|\int_{t_1}^{t_2}G(X(t),t)\dt\right|
			\le C_T R\log(\e+R).
		\end{equation}
	\end{lemma}
	
	\begin{proof}
		For $\epsilon>0$ regularize the kernel by setting
		\[
		K_{\ell,\epsilon}(\xi)=
		\eta(|\xi|/\ell)\frac{\xi}{2\pi(|\xi|^2+\epsilon^2)} .
		\]
		Let $\Pi_{X,\epsilon},M_{X,\epsilon}$ denote the quantities in
		\eqref{def-pot} with $K_\ell$ replaced by $K_{\ell,\epsilon}$.
		For each fixed approximation, \eqref{eq:local-reg} and
		\eqref{scale-cost} give
		\[
		\min_{[0,T]}\ell>0,\qquad
		\min_{[0,T]}m\ge
		\pi(\min_{[0,T]}\ell)^2\min_{Q_L\times[0,T]}\rho>0 .
		\]
		These lower bounds justify differentiation for fixed $L$.
		Indeed \eqref{derivative-c} gives $c_X\in W^{1,1}(0,T)$,
		and the spatially smooth kernel with $\epsilon>0$ can be used in
		\eqref{path-transport} by $W^{1,1}$ approximation of $\ell$ and $X$
		in time. The material derivative in the $y$ variable satisfies
		\begin{align*}
			&D_t\big[K_{\ell(t),\epsilon}(y-X(t))\big]\\
			&\quad=\ell'\partial_\ell K_{\ell,\epsilon}(y-X)
			-\big(X'\cdot\nabla\big)K_{\ell,\epsilon}(y-X)
			+\big(u(y)\cdot\nabla\big)K_{\ell,\epsilon}(y-X)\\
			&\quad=\ell'\partial_\ell K_{\ell,\epsilon}(y-X)
			+\big((u(y)-u(X))\cdot\nabla\big)K_{\ell,\epsilon}(y-X).
		\end{align*}
		Thus, applying \eqref{path-transport} to the product in the definition
		of $\Pi_{X,\epsilon}$, we obtain
		\begin{align*}
			\Pi_{X,\epsilon}'
			&=\int K_{\ell,\epsilon}(y-X)\cdot\rho D_t v\dd y
			-c_X'\cdot M_{X,\epsilon}\\
			&\quad+\int\rho(v-c_X)\cdot
			\big((u(y)-u(X))\cdot\nabla\big)K_{\ell,\epsilon}(y-X)\dd y\\
			&\quad+\ell'\int\rho(v-c_X)\cdot
			\partial_\ell K_{\ell,\epsilon}(y-X)\dd y .
		\end{align*}
		All spatial integrals in this proof are over $Q_L$ unless a smaller
		domain is indicated.
		
		For $\xi\ne0$, differentiation of each component gives
		\begin{align*}
			2\pi\partial_j(K_{\ell,\epsilon})_i(\xi)
			&=\eta(|\xi|/\ell)
			\left(\frac{\delta_{ij}}{|\xi|^2+\epsilon^2}
			-\frac{2\xi_i\xi_j}{(|\xi|^2+\epsilon^2)^2}\right)\\
			&\quad+\eta'(|\xi|/\ell)
			\frac{\xi_i\xi_j}{\ell|\xi|(|\xi|^2+\epsilon^2)}.
		\end{align*}
		It follows that, independently of $\epsilon$,
		\begin{equation}\label{kernel-major}
			|K_{\ell,\epsilon}(\xi)|+
			|\ell\partial_\ell K_{\ell,\epsilon}(\xi)|
			+|\xi||\nabla K_{\ell,\epsilon}(\xi)|
			\le \frac{C}{|\xi|}\mathbf 1_{\{0<|\xi|\le\ell\}} .
		\end{equation}
		The matrix is symmetric, and its trace is
		\[
		\Div K_{\ell,\epsilon}(\xi)
		=\eta(|\xi|/\ell)\frac{\epsilon^2}{\pi(|\xi|^2+\epsilon^2)^2}
		-a_\ell(\xi)\frac{|\xi|^2}{|\xi|^2+\epsilon^2}.
		\]
		For every $a>0$ the planar radial integral is
		\[
		\int_{|\xi|<a}
		\frac{\epsilon^2\dd\xi}{\pi(|\xi|^2+\epsilon^2)^2}
		=\int_0^a\frac{2s\epsilon^2\dd s}{(s^2+\epsilon^2)^2}
		=\frac{a^2}{a^2+\epsilon^2}.
		\]
		Consequently the first term of the trace tends to $\delta_0$,
		and the second to $-a_\ell$. Integration by parts gives, for
		almost every $t$,
		\begin{align*}
			\int K_{\ell,\epsilon}(y-X)\cdot\nabla G(y)\dd y
			&=-\int \Div K_{\ell,\epsilon}(y-X)G(y)\dd y\\
			&\longrightarrow -G(X)+A_\ell G(X),\\
			\int K_{\ell,\epsilon}(y-X)\cdot\nabla^\perp\omega(y)\dd y
			&=-\int(\nabla^\perp\cdot K_{\ell,\epsilon})(y-X)\omega(y)\dd y=0 .
		\end{align*}
		Here $G\in L^1(0,T;C^0(Q_L))$ by \eqref{eq:local-reg} on the
		fixed torus and $\|\Div K_{\ell,\epsilon}\|_1\le2$.
		This suffices for the first convergence in $L^1(0,T)$.
		
		By \eqref{eq:local-reg} on a fixed torus,
		$\dot u\in L^2(0,T;H^1)$, whence
		$\rho D_t v=\rho\dot u-\rho D_tz\in L^2(0,T;L^4)$ by
		\eqref{z-est}. For almost every $t$, dominated convergence gives
		$\|K_{\ell,\epsilon}-K_\ell\|_{4/3}\to0$ since
		$\int_{|y|\le\ell}|y|^{-4/3}\dd y=3\pi\ell^{2/3}$. Thus
		\[
		\int_0^T\left|\int(K_{\ell,\epsilon}-K_\ell)(y-X)
		\cdot\rho D_tv\dd y\right|\dt
		\le\int_0^T\|K_{\ell,\epsilon}-K_\ell\|_{4/3}
		\|\rho D_tv\|_4\dt\longrightarrow0 .
		\]
		Integrating in time and passing to the limit $\epsilon\downarrow0$,
		we obtain, in the sense of absolutely continuous functions,
		\begin{equation}\label{path-D}
			\begin{aligned}
				\Pi_X'&=\int K_\ell(y-X)\cdot\rho D_t v\dd y
				-c_X'\cdot M_X+\mathcal J_1+\mathcal J_2,\\
				\mathcal J_1&=\int\rho(v-c_X)\cdot
				\big((u(y)-u(X))\cdot\nabla\big)K_\ell(y-X)\dd y,\\
				\mathcal J_2&=\ell'\int\rho(v-c_X)\cdot
				\partial_\ell K_\ell(y-X)\dd y .
			\end{aligned}
		\end{equation}
		By \eqref{pressure-split} and the preceding computation,
		\begin{equation}\label{path-force}
			\begin{aligned}
				\int K_\ell(y-X)\cdot\rho D_tv\dd y
				&=-G(X)+A_\ell G(X)-\int K_\ell(y-X)\cdot(\Div S+\rho D_tz)\dd y .
			\end{aligned}
		\end{equation}
		We now give the integrable majorants for all remaining terms.
		They apply equally to the regularized quantities by
		\eqref{kernel-major}.

		From \eqref{osc-v} and \eqref{kernel-major},
		\begin{align*}
			|\mathcal J_1|
			&\le C R\ell^{1/2}\|\nabla u\|_4\|\nabla v\|_4
			\int_{|\xi|\le\ell}|\xi|^{-3/2}\dd\xi\\
			&\le C R\ell^{1/2}\|\nabla u\|_4\|\nabla v\|_4
			\int_0^\ell s^{-1/2}\dd s\\
			&\le C R\ell\|\nabla u\|_4\|\nabla v\|_4
			\le C\frac{1+\|\nabla u\|_4^2}{\sqrt H}.
		\end{align*}
		Indeed, by \eqref{w-est-1}, $\|\nabla v\|_4\le\|\nabla u\|_4+C$.
		The integrability of $|\xi|^{-3/2}$ near the origin justifies
		passing to the limit in the term containing $\nabla K_{\ell,\epsilon}$.
		In particular there is no additional point mass in $\mathcal J_1$.
		By \eqref{pot-bd},
		\[
		|\mathcal J_2|
		\le\frac{|\ell'|}{\ell}
		\int|\ell\partial_\ell K_\ell(y-X)|\rho|v-c_X|\dd y
		\le C\frac{|\ell'|}{\ell}.
		\]
		Adding \eqref{center-bd} and integrating, we find
		\begin{equation}\label{J-bound}
			\begin{aligned}
				&\int_0^T\big(|\mathcal J_1|+|\mathcal J_2|+|c_X'\cdot M_X|\big)\dt\\
				&\quad\le C\int_0^T\left(
				\frac{1+\|\nabla u\|_4^2}{\sqrt H}+
				\frac{|\ell'|}{\ell}+\sqrt R\,\|\sqrt\rho\,\dot u\|_2\right)\dt
				+C\sqrt{RT}\left(\int_0^T\|\nabla u\|_2^2\dt\right)^{1/2}\\
				&\quad\le C_T R\log(\e+R).
			\end{aligned}
		\end{equation}
		The last inequality follows from \eqref{norm-H}, \eqref{scale-cost}
		and \eqref{eq:basic}.
		
		Using \eqref{kernel-major} with exponent $4/3$, we obtain
		\[
		\|K_{\ell,\epsilon}\|_{4/3}+\|K_\ell\|_{4/3}
		\le C\left(\int_0^\ell s^{-1/3}\dd s\right)^{3/4}
		\le C\ell^{1/2}.
		\]
		For the pressure correction, \eqref{w-est-1} gives
		\begin{align*}
			\int_0^T\!\!\int |K_\ell(y-X)|\,|\rho D_tz|\dd y\dt
			&\le C\int_0^T\ell^{1/2}\|\rho D_tz\|_4\dt\\
			&\le C\sqrt T\left(\int_0^T\|\nabla u\|_2^2\dt\right)^{1/2}\le C_T .
		\end{align*}
		For the elastic force we have
		\[
		(\Div S)_i=
		\sum_{j=1}^2\partial_j(\partial_i d\cdot\partial_j d)
		-\frac12\partial_i|\nabla d|^2
		=\partial_i d\cdot\Delta d .
		\]
		Each component of $\nabla^2d$ has mean zero. Applying
		\eqref{director-p} and \eqref{app:large} at exponent $8$, we get
		\begin{align*}
			\|\Div S\|_4
			&\le C\|\nabla d\|_8\|\nabla^2 d\|_8\\
			&\le C\|\nabla^2d\|_2^{1/4}\|\nabla^3d\|_2^{3/4}
			\le C H^{1/8}\|\nabla^3d\|_2^{3/4}.
		\end{align*}
		Since $\ell^{1/2}=R^{-1/2}H^{-1/4}$,
		\begin{equation}\label{Slocal}
			\begin{aligned}
				\int |K_\ell(y-X)|\,|\Div S|\dd y
				&\le C\ell^{1/2}H^{1/8}\|\nabla^3d\|_2^{3/4}\\
				&= C R^{-1/2}H^{-1/8}\|\nabla^3d\|_2^{3/4}
				= C R^{-1/2}H^{1/4}\left(\frac{\|\nabla^3d\|_2^2}H\right)^{3/8}.
			\end{aligned}
		\end{equation}
		H\"older's inequality and  \eqref{H-base} gives
		and \eqref{log-H},
		\begin{align*}
			&\int_0^T\!\!\int |K_\ell(y-X)|\,|\Div S|\dd y\dt\\
			&\quad\le C R^{-1/2}\left(\int_0^T H\dt\right)^{1/4}
			\left(\int_0^T\frac{\|\nabla^3d\|_2^2}H\dt\right)^{3/8}T^{3/8}\\
			&\quad\le C_T R^{-1/8}\big[\log(\e+R)\big]^{3/8}\le C_T .
		\end{align*}
		The final inequality uses $\log(\e+R)\le C R^{1/3}$ for $R\ge1$.
		In particular the estimate needs no positive lower bound for $\rho$.
		
		At fixed time the majorants in Steps 2 and 3 are integrable in
		space. Their integrals are bounded by the integrable functions of
		time just computed. The same proof as for \eqref{mass-k} and
		\eqref{pot-bd} gives
		\[
		|M_{X,\epsilon}|\le C\sqrt{Rm},\qquad
		|\Pi_{X,\epsilon}|\le C,\qquad
		(M_{X,\epsilon},\Pi_{X,\epsilon})\longrightarrow(M_X,\Pi_X)
		\]
		at both endpoints and throughout the interval. Dominated convergence
		therefore justifies \eqref{path-D} and \eqref{path-force} in their
		integrated forms. Combining them, we have
		\begin{align*}
			\int_{t_1}^{t_2}G(X(t),t)\dt
			&=\Pi_X(t_1)-\Pi_X(t_2)+\int_{t_1}^{t_2}A_\ell G(X(t),t)\dt\\
			&\quad+\int_{t_1}^{t_2}
			\big(\mathcal J_1+\mathcal J_2-c_X'\cdot M_X\big)\dt\\
			&\quad-\int_{t_1}^{t_2}\!\!\int
			K_\ell(y-X)\cdot(\Div S+\rho D_tz)\dd y\dt .
		\end{align*}
		It follows from \eqref{pot-bd}, \eqref{avg-bound}, \eqref{J-bound}
		and Step 3 that the absolute value of the left-hand side is bounded
		by $C_T R\log(\e+R)$, proving \eqref{path-bd}.
	\end{proof}
	
	\begin{proof}[Proof of Proposition~\ref{prop:rho}]
		Now we turn to proof the upper bound of \(\rho\) for any \([0,T]\). For every
		$s \in [0,T]$  invoking \eqref{linear-form} we have 
		\begin{align*}
			\Theta(\rho(x,t))
			&=\Theta(\rho_{0,L}(X(0)))
			-\int_0^t(P+G)(X(s),s)\dd s\\
			&\le\sup_{Q_L}\Theta(\rho_{0,L})
			+\left|\int_0^tG(X(s),s)\dd s\right|\\
			&\le C+C_T R\log(\e+R), 
		\end{align*}
		where we have considering that $P\ge0$.
		Here $\Theta$ is increasing and the initial densities are uniformly
		bounded above. For $\rho\ge1$ we have $\rho^\beta\le\beta\Theta(\rho)$,
		while for $0<\rho<1$ we use $\rho^\beta\le1$. Hence
		\begin{equation}\label{closure}
			\begin{aligned}
				R^\beta \le 2^{\beta-1}\left(1+\sup_{0\le t\le T}
				\|\rho(t)\|_\infty^\beta\right) \le C_T\big(1+R\log(\e+R)\big).
			\end{aligned}
		\end{equation}
		For $\beta>1$, Young's inequality gives that 
		\[
		R\le C_T.
		\]
	\end{proof}
	Returning to \eqref{log-H}, we obtain
	\begin{equation}\label{low-estiamte}
		\begin{aligned}
			\sup_{0\le t\le T} H(t)
			&\le \exp\!\big(C_T R\log(\e+R)\big)\le C_T,\\
			\int_0^T(\|\sqrt\rho\,\dot u\|_2^2+\|\nabla^3d\|_2^2)\dt
			&\le \left(\sup_{0\le t\le T}H(t)\right)
			\int_0^T\frac{\|\sqrt\rho\,\dot u\|_2^2+\|\nabla^3d\|_2^2}{H}\dt\le C_T .
		\end{aligned}
	\end{equation}
	We have proved the uniform estimate
	\begin{equation}\label{low-final}
		\sup_{0\le t\le T}\big(\|\rho(t)\|_\infty+H(t)\big)
		+\int_0^T(\|\sqrt\rho\,\dot u\|_2^2+\|\nabla^3d\|_2^2)\dt\le C_T .
	\end{equation}
	
	\section{Higher order estimates}\label{sec:high}
	Since we have \eqref{density-bound} and  \eqref{low-final}, we can do higher order estimates about \((\rho,u,d)\).
	\begin{proposition}
		Under the condition of Theorem \ref{thm:main}, there is a constant  \(C\) depending on \(\mu,\beta,\gamma,T, a, E\) and initial data, such that
		\begin{equation}
			\begin{aligned}
				&\sup_{0 \leq t leq T} \left(  \| \rho \|_{H^1 \cap W^{1,q}} + \|\rho \wt^a  \|_{ L^1 \cap  H^1 \cap W^{1,q}} +t\| \wt^\frac{a}{2}\nabla^3 d \|_{2}^2 \right)  \\
				&+ \sup_{0 \leq t \leq T} \left( \| \nabla u \|_2^2 + t \|\nabla^2 u \|_{2}^2 + t\|d_t\|_{H^1}^2 + t\| \nabla d \|_2^2  + t \| \sqrt{\rho} u_t \|_{2}^2 \right) \\
				&+ \int_{0}^{T} \left(  \N{\nabla u}\infty+\N{\nabla^2u}2^2+\N{\nabla^2u}q^{\frac{1+q}{q}}
				+t\N{\nabla^2u}q^2   \right) dt \\
				&+ \int_{0}^{T} \left( t\|  \wt^\frac{a}{2} \nabla^2d\|_2^2 +t\| \wt^\frac{a}{2} \nabla^3d\|_2^2 +\|\sqrt\rho\,u_t\|_2^2+\|d_t\|_{H^1}^2 \right)  dt \leq C.
			\end{aligned}
		\end{equation}
	\end{proposition}
	\begin{proof}
		Since our preceding estiame \eqref{density-bound} and  \eqref{low-final}, the calculations on higher order estimates  are totally same to Section 4 in \cite{ZZ}.
		we omit here.
	\end{proof}

	\section{Proof of Theorem \ref{thm:main}}
	The following local existence theorem can be find in \cite{ZZ} and \cite{Wenhuanyao2012}. 
	\subsection{Local existence with vacuum}
	For a triple
	$(\rho,u,d)$ on $\R^2$, define
	\[
	\mathcal D(\rho,u,d)=\|\wt^a\rho\|_{1}+\|\wt^a\rho\|_{H^\cap}
	+\|\wt^a\rho\|_{W^{1,q}}
	+\|\sqrt\rho u\|_2+\|\nabla u\|_2+
	\|\wt^{\frac{a}{2}}\nabla d\|_2+\|\nabla^2d\|_2 .
	\]
	\begin{lemma}[Local existence, uniqueness and continuation]\label{lem:local}
		Suppose that \eqref{laws}, $\rho_0\ge0$, $u_0\in H^1_{\rm loc}(\R^2)$,
		$|d_0|=1$ and \eqref{data}. 
		Suppose that for some $K<\infty$,
		$N\ge1$ and $m_*>0$,
		\begin{equation}\label{eq:local-reg}
			\mathcal D(\rho_0,u_0,d_0)\le K,\qquad
			\int_{B_N}\rho_0\dx\ge m_* .
		\end{equation}
		There is a time $T_0=T_0(K,m_*,N,\mu,\beta,\gamma,q,a,\eta_0)>0$
		on which \eqref{system}, \eqref{initial}, \eqref{far} have a unique
		strong solution in \eqref{regularity}, with $\rho\ge0$ and $|d|=1$.
		
		In particular, a finite maximal time $T_*$ is impossible if the bounds
		in \eqref{eq:local-reg} hold with common constants along a sequence of
		regular times increasing to $T_*$.
	\end{lemma}
	\begin{proof}
		We use the weighted estimates of Li and Liang
		\cite[Theorem~1.1]{LiLiang} and the approximation method of
		Huang and Li \cite[Lemma~2.1 and Section~6]{HLplane} as a guide.
		For the coupling see Huang, Wang and Wen
		\cite[Theorem~1.2]{Wenhuanyao2012} and the two-dimensional local
		theory of Liu, Zheng, Li and Liu \cite{LiuYZhengS2017}.We omit the proof and only give two important sketch.
		
		\textbf{(i) The weight and the initial director} 
		On $\R^2$ the original weight itself satisfies (see \cite[Lemma~2.4]{HLplane} )
		\begin{equation}\label{eq:weights}
			\begin{aligned}
				&|\nabla^j\log \wt^a|\le C(1+|x|)^{-j}\quad(j=1,2),\\
				&|\nabla \wt^a|\le C \wt^{\frac{a}{2}},\qquad
				|\nabla\log \wt^a|\le C\wt^{-1/2},\qquad \wt^a\ge c(1+|x|)^a .
			\end{aligned}
		\end{equation}
		Indeed,
		\[
		\partial_i\log \wt=\frac{x_i}{\e+|x|^2}
		\left(1+\frac{2(1+\eta_0)}{\log(\e+|x|^2)}\right).
		\]
		Differentiation gives the second derivative bound, and
		$\sup_x \wt^{a/2}/(1+|x|)<\infty$ since $a<2$.
		
		For $\mathcal A_s=\{s<|x|<4s\}$, $s\ge1$, we have
		\[
		\|\nabla d_0\|_{L^2(\mathcal A_s)}
		\le Cs^{-a/2}\| \wt^{\frac{a}{2}}\nabla d_0\|_2,\qquad
		\|\nabla d_0\|_4^2\le C\|\nabla d_0\|_2\|\nabla^2d_0\|_2 .
		\]
		Apply Morrey's inequality with exponent $8/3$ on the rescaled annulus.
		Interpolation gives
		\[
		\osc_{\mathcal A_s}d_0
		\le Cs^{1/4}\|\nabla d_0\|_{L^{8/3}(\mathcal A_s)}
		\le Cs^{1/4}\|\nabla d_0\|_{L^2(\mathcal A_s)}^{1/2}
		\|\nabla d_0\|_4^{1/2}
		\le Cs^{-(a-1)/4}.
		\]
		As consecutive dyadic annuli overlap and $a>1$, summation gives
		$\osc_{\{|x|>s\}} d_0\le Cs^{-(a-1)/4}$. Hence $d_0$ has a unique
		limit $d_\infty\in\Sph^2$. 
		
		\textbf{(ii) Approximation to allow vacuum} 
		We use a sequence $\delta \rightarrow 0$. Following \cite[Section~6]{HLplane}, set
		\begin{equation}\label{eq:gauss}
			\rho_0^\delta=\widehat\rho_0^\delta+\delta\exp(-|x|^2),
			\qquad 0\le\widehat\rho_0^\delta\in C_c^\infty(\R^2).
		\end{equation}
		Thus $\rho_0^\delta(x)>0$ at each point and
		$\inf_{\R^2}\rho_0^\delta=0$. 
		We choose $u_0^\delta,d_0^\delta-d_\infty\in C_c^\infty(\R^2)$ with
		$|d_0^\delta|=1$ and
		\begin{equation}\label{eq:whole-data}
			\begin{aligned}
				&\|\wt^a(\rho_0^\delta-\rho_0)\|_{L^1(\R^2)\cap H^1(\R^2)\cap W^{1,q}(\R^2)}
				+\|\sqrt{\rho_0^\delta}u_0^\delta-\sqrt{\rho_0}u_0\|_2
				+\|\nabla(u_0^\delta-u_0)\|_2\longrightarrow0,\\
				&\|d_0^\delta-d_0\|_\infty
				+\|\wt^{\frac{a}{2}}\,\nabla(d_0^\delta-d_0)\|_2
				+\|\nabla^2(d_0^\delta-d_0)\|_2\longrightarrow0 .
			\end{aligned}
		\end{equation}
	\end{proof}
	
	\subsection{Global existence of the solution}
	\begin{proof}
		With highoder estiame in Section \ref{sec:high} and local existence in Lemma \ref{lem:local}, the procedure of extending a local solution to a global solution is quite standard and is same as the argument in Section 5 in \cite{ZZ} ; for details, see Proposition 5.1 in \cite{HLperiodic}. 
	\end{proof}

	\subsection{The velocity at spatial infinity}
	
	\noindent\textit{Cancellation and a spatial moment.}
	For almost every $t>0$, put $f=\rho\dot u$ and
	$\mathcal T=\mu\nabla u+((\mu+\lambda)\Div u-P)I_2-S$.
	By \eqref{regularity} and $\wt^a\ge c(1+|x|)$,
	\[
	\begin{aligned}
		\int (1+|x|^{1/2})|f|\dx
		&\le C\left(\int \wt^a\rho\dx\right)^{1/2}\|\sqrt\rho\dot u\|_2,\\
		\|\mathcal T\|_2
		&\le C_T\|\nabla u\|_2+C\|\rho\|_{2\gamma}^\gamma+
		C\|\nabla d\|_4^2\le C_T .
	\end{aligned}
	\]
	The logarithmic cut-offs above satisfy
	\[
	\|\nabla\chi_R\|_2^2
	\le\frac{C}{(\log R)^2}\int_R^{R^2}\frac{\dd s}{s}
	=\frac C{\log R}.
	\]
	Testing $f=\Div\mathcal T$ by $\chi_R$ componentwise yields
	\[
	\left|\int f\dx\right|
	=\lim_{R\to\infty}\left|\int \mathcal T\nabla\chi_R\dx\right|
	\le\lim_{R\to\infty}\|\mathcal T\|_2\|\nabla\chi_R\|_2=0.
	\]
	
	\medskip\noindent\textit{Improved integrability of $\nabla u$.}
	For $x\ne0$ let
	\[
	\Gamma_{ij}(x)=\frac1\mu\left(
	\frac{\delta_{ij}}{2\pi}\log|x|
	-\frac1{16\pi}\partial_{ij}
	\big(|x|^2(\log|x|-1)\big)\right).
	\]
	Indeed
	$\Delta(|x|^2(\log|x|-1))=4\log|x|$ and
	$\Delta\log|x|=2\pi\delta_0$ in distributions, so that
	\[
	\mu\Delta\Gamma_{ij}=\delta_{ij}\delta_0
	-\frac1{4\pi}\partial_{ij}\log|x|,\qquad
	\mu\partial_i\sum_k\partial_k\Gamma_{kj}
	=\frac1{4\pi}\partial_{ij}\log|x|.
	\]
	Thus $\Gamma$ is a fundamental matrix of $\mu(\Delta+\nabla\Div)$.
	The kernel $K=\nabla\Gamma$ is homogeneous of degree $-1$, with
	$|K(x)|\le C|x|^{-1}$ and $|\nabla K(x)|\le C|x|^{-2}$.
	For $|\nu|=1$,
	\[
	\begin{aligned}
		\int |K(x-\nu)-K(x)|^{4/3}\dx
		&\le C\int_{|x|\le2}\big(|x-\nu|^{-4/3}+|x|^{-4/3}\big)\dx\\
		&\quad+C\int_{|x|>2}|x|^{-8/3}\dx\le C .
	\end{aligned}
	\]
	The second integral uses the mean value theorem along $x-s\nu$,
	$0\le s\le1$. Rescaling by $|y|$ gives
	$\|K(\cdot-y)-K\|_{4/3}\le C|y|^{2/(4/3)-1}=C|y|^{1/2}$.
	Since $\int f\dx=0$, Minkowski's inequality yields
	\[
	\begin{aligned}
		\|K*f\|_{4/3}
		&=\left\|\int\big(K(\cdot-y)-K(\cdot)\big)f(y)\dd y\right\|_{4/3}\\
		&\le C\int |y|^{1/2}|f(y)|\dd y\le C_T\|\sqrt\rho\dot u\|_2 .
	\end{aligned}
	\]
	On the other hand,
	\[
	\mu(\Delta u+\nabla\Div u)
	= f+\nabla(P-\lambda\Div u)+\Div S,
	\]
	and
	\[
	\begin{aligned}
		\|P\|_{4/3}+\|\lambda\Div u\|_{4/3}+\|S\|_{4/3}
		&\le \|\rho\|_{4\gamma/3}^\gamma+
		\|\rho\|_{4\beta}^\beta\|\Div u\|_2+C\|\nabla d\|_{8/3}^2
		\le C_T .
	\end{aligned}
	\]
	For $\xi\ne0$ the symbol of $(\partial_a\Gamma)*\partial_b$ is
	\[
	\frac{\xi_a\xi_b}{\mu|\xi|^2}
	\left(I_2-\frac{\xi\otimes\xi}{2|\xi|^2}\right),
	\qquad
	(I_2+\nu\otimes\nu)^{-1}=I_2-\frac12\nu\otimes\nu
	\quad (|\nu|=1).
	\]
	Each entry is a sum of products of Riesz multipliers.
	By \eqref{app:cz}, the resulting
	representation of $\nabla u$ belongs to $L^{4/3}$. Its difference
	from $\nabla u$ solves the homogeneous constant-coefficient equation.
	The symbol $-\mu(|\xi|^2I_2+\xi\otimes\xi)$ is invertible for $\xi\ne0$,
	so the difference is a polynomial. Every element of
	$L^2+L^{4/3}$ has level sets of finite measure at all positive
	thresholds. Thus this polynomial vanishes. We obtain
	\begin{equation}\label{far:gradient}
		\|\nabla u(t)\|_{4/3}\le C_T(1+\|\sqrt\rho\dot u(t)\|_2).
	\end{equation}
	
	\medskip\noindent\textit{The spatial limit at every positive time.}
	The homogeneous Sobolev inequality \eqref{app:sob} yields a constant
	vector $c(t)$ with
	\[
	\|u(t)-c(t)\|_4\le C\|\nabla u(t)\|_{4/3}.
	\]
	This constant is unique since the only constant in $L^4(\R^2)$ is
	zero. For $0<\delta\le t\le T$, 
	\eqref{app:large} and \eqref{far:gradient} give at regular times
	\[
	\begin{aligned}
		&\|u(t)-c(t)\|_4+\|\nabla u(t)\|_4\\
		&\quad\le C_T\big(1+\|\sqrt\rho\dot u(t)\|_2+
		\|\nabla u(t)\|_2^{1/2}\|\nabla^2u(t)\|_2^{1/2}\big)
		\le C_{\delta,T},\\
		&|c(t)|\le |\|\sqrt\rho\,\dot u\|_2(0)|^{-1/2}\|u(t)\|_{L^2(\|\sqrt\rho\,\dot u\|_2(0))}
		+|\|\sqrt\rho\,\dot u\|_2(0)|^{-1/4}\|u(t)-c(t)\|_4\le C_{\delta,T}.
	\end{aligned}
	\]
	Here $\|\sqrt\rho\,\dot u\|_2(0)$ denotes the unit ball.
	By \eqref{weighted-v} and \eqref{regularity},
	$u\in H^1(\delta,T;H^1(B))\subset C([\delta,T];H^1(B))$
	on every fixed ball. For regular times $t_j\to t\in[\delta,T]$
	extract a subsequence such that
	\[
	c(t_j)\to c_\infty,\qquad
	u(t_j)-c(t_j)\rightharpoonup u(t)-c_\infty
	\quad\text{in }W^{1,4}(\R^2).
	\]
	The local strong limit identifies the weak limit. Uniqueness of the
	constant makes $c_\infty$ independent of the subsequence, so this defines
	$c(t)$ for every positive time. The same argument now applies to
	arbitrary sequences of times and gives $c\in C((0,\infty);\R^2)$.
	By \eqref{app:morrey}, $u(t)-c(t)$ is uniformly continuous in space.
	Since it belongs to $L^4$, the disjoint-ball argument used for
	$d(t)-d_0$ shows that
	\[
	\lim_{|x|\to\infty}u(x,t)=c(t),\qquad
	\lim_{|x|\to\infty}(\rho,\rho u)(x,t)=(0,0).
	\]
	For the second limit use $0\le\rho(x,t)\le C_T w(x)^{-1}$, which
	extends to all times by local continuity. If $\rho_0,d_0$ are even
	and $u_0$ is odd, then
	$(\rho(-x,t),-u(-x,t),d(-x,t))$ solves the same initial value problem.
	Uniqueness gives $c(t)=-c(t)$, hence $c(t)=0$.
	This completes the proof of Theorem~\ref{thm:main}.
	
	\begin{remark}\label{rem:farfield}
		The initial momentum alone cannot force the velocity limit to vanish.
		Take a smooth compactly supported nonzero radial density, zero initial
		velocity and $d_0=d_\infty$. Then $d=d_\infty$ by uniqueness
		and invariance under rotations about $d_\infty$, and $c(t)=0$ by
		parity. For a constant vector $h\ne0$ set
		\[
		\widetilde\rho(x,t)=\rho(x-ht,t),\qquad
		\widetilde u(x,t)=u(x-ht,t)+h,\qquad \widetilde d(x,t)=d_\infty .
		\]
		For any field $\psi$,
		\[
		(\partial_t+\widetilde u\cdot\nabla)\big(\psi(x-ht,t)\big)
		=(D_t\psi)(x-ht,t).
		\]
		Hence the translated fields solve \eqref{system}. On $[0,T]$,
		$w(x)\asymp_{h,T}w(x-ht)$, and the additional terms in
		$\partial_t\widetilde u$ and $\nabla\partial_t\widetilde u$ are
		translations of $-h\cdot\nabla u$ and $-h\cdot\nabla^2u$, respectively.
		These obey \eqref{regularity} by the bounds on $\rho,\nabla u,\nabla^2u$.
		For $\chi\in C_c^\infty(\R^2)$ equal to one on $\operatorname{supp}\rho_0$,
		\[
		(\widetilde\rho\widetilde u)|_{t=0}
		=\rho_0 h=\rho_0(h\chi),\qquad
		\lim_{|x|\to\infty}\widetilde u(x,t)=h .
		\]
		Thus even a compactly supported representative $h\chi$ of the
		initial velocity may give rise to a nonzero limit at positive times.
	\end{remark}

\bigskip

\noindent {\bf Acknowledgments:}
The research of Yu Mei is supported by the National Natural Science Foundation of China No. 12571241 and No. 12371227. The authors acknowledge the use of generative AI tools in developing and checking mathematical arguments and in drafting and revising the manuscript. The authors take full responsibility for the content of the manuscript.	

\bibliographystyle{plain}
\bibliography{ref}

\end{document}